\documentclass[11pt,letterpaper]{article}
\usepackage[T1]{fontenc}
\usepackage{lmodern}
\usepackage{amsmath,amssymb,amsthm}
\newtheorem{auxlemma}{Auxiliary Lemma}

\allowdisplaybreaks
\usepackage[letterpaper,margin=1in]{geometry}
\usepackage[hidelinks]{hyperref}
\hypersetup{
  pdftitle={Symmetric spectral extremal graphs for families whose decomposition family contains a linear forest},
  pdfauthor={A.-H. Nokhodkar},
  pdfsubject={Spectral extremal graph theory},
  pdfkeywords={spectral extremal graphs, decomposition family, linear forest, symmetry, stability}
}
\numberwithin{equation}{section}
\newtheorem{theorem}{Theorem}[section]
\newtheorem{lemma}[theorem]{Lemma}
\newtheorem{proposition}[theorem]{Proposition}
\newtheorem{corollary}[theorem]{Corollary}

\theoremstyle{definition}\newtheorem{definition}[theorem]{Definition}
\theoremstyle{remark}
\newcommand{\F}{\mathcal F}\newcommand{\M}{\mathcal M}\newcommand{\D}{\mathcal D}
\newcommand{\SPEX}{\operatorname{SPEX}}\newcommand{\EX}{\operatorname{EX}}
\title{Symmetric spectral extremal graphs for families whose decomposition family contains a linear forest}
\author{A.-H. Nokhodkar\\[4pt]
\small Department of Pure Mathematics, Faculty of Mathematical Sciences\\
\small University of Kashan, Kashan, Iran\\
\small Correspondence: \href{mailto:a.nokhodkar@kashanu.ac.ir}{\texttt{a.nokhodkar@kashanu.ac.ir}}}
\date{}
\begin{document}
\maketitle

\begin{abstract}
Let $\F$ be a finite family of graphs with minimum chromatic number
$p+1\ge3$. Suppose that its decomposition family contains a linear
forest. We prove that, for every sufficiently large $n$, there exists
an $n$-vertex $\F$-free graph of maximum adjacency spectral radius with
the following symmetry: deleting a bounded number of vertices leaves
a complete join of $p$ parts of order $n/p+O(1)$, each consisting of
copies of one bounded connected graph, with corresponding vertices
having identical neighbourhoods in the deleted set. This answers a question
of Fang, Goryainov, Krotov, Lin and Zhai. Moreover, for every fixed
$C_0\ge0$, all $\F$-free graphs with spectral deficit at most $C_0/n$
admit the same balance and complete-join structure after deletion of a bounded number of vertices in every maximum $p$-cut, although several bounded component
types may occur on each side. A four-member forbidden family shows
that this tolerance is sharp in general. We also show that the constant term in the extremal spectral
radius is the maximum of a finite set of rational values. On each
residue class modulo a fixed positive integer, a single template is
eventually extremal and the radius has a convergent expansion in powers
of $1/n$ with rational coefficients. For $\F=\{P_4\vee E_4\}$,
where $E_4$ is the edgeless graph on four vertices, the constant term
is $2$.
\end{abstract}
\section{Introduction}
The classical Tur\'an problem asks for the maximum number of edges in a graph avoiding a prescribed family of subgraphs. Tur\'an's theorem~\cite{Turan} identifies the balanced complete multipartite graph as the unique extremiser for a forbidden clique. The Erd\H{o}s--Stone theorem~\cite{ES} and the subsequent work of Erd\H{o}s and Simonovits~\cite{ESS} show that, for a finite forbidden family $\F$ with minimum chromatic number $p+1\ge3$,
\[
\operatorname{ex}(n,\F)=\left(1-\frac1p\right)\frac{n^2}{2}+o(n^2).
\]
The stability theory of Simonovits~\cite{SimonStab} complements this asymptotic formula by describing the multipartite structure of near-extremal graphs. His later theory of decomposition families and symmetric extremal graphs~\cite{Simonovits,SimonovitsDIMACS} gives a more precise structural conclusion when the decomposition family contains a linear forest: an edge extremiser can be chosen from a class with a bounded exceptional set and repeated bounded connected components.

The spectral Tur\'an problem replaces the edge count by the largest adjacency eigenvalue. Nikiforov's spectral Tur\'an theorem~\cite{NikTuran} and spectral Erd\H{o}s--Stone--Bollob\'as theorem~\cite{NikESB} provide the corresponding exact clique result and leading-order asymptotics. In the notation of the present paper, the latter yields
\[
\operatorname{spex}(n,\F)=\left(1-\frac1p\right)n+o(n).
\]
Two distinct structural questions arise beyond this leading term. The first is spectral consistency, namely whether $\SPEX(n,\F)\subseteq\EX(n,\F)$ for all sufficiently large $n$. The second is spectral symmetry, namely whether $\SPEX(n,\F)\cap\D(n,p,\varphi)\ne\varnothing$ for some constant $\varphi$ and all sufficiently large $n$, where the structural class $\D$ is defined below. These questions concern different structural properties.

Cioab\u{a}, Desai and Tait~\cite{CDT} showed through the odd-wheel problem that spectral and edge extremality need not agree. They conjectured consistency when the edge extremisers are Tur\'an graphs with a bounded number of added edges. Wang, Kang and Xue~\cite{WKX} confirmed the conjecture and established consistency under the weaker numerical condition $\operatorname{ex}(n,F)=e(T_p(n))+O(1)$ for a fixed forbidden graph $F$.

Fang, Tait and Zhai~\cite{FTZ}
proved this containment when the extremal edge count lies below
$e(T_p(n))+\lfloor n/(2p)\rfloor$ for all large $n$, where $p+1$
is the minimum chromatic number of the family. Byrne~\cite{Byrne}
extended this implication for $p\ge3$ to a larger linear threshold, which is sharp up to integrality considerations.

For the symmetry question, Simonovits' classical theorem is the natural point of departure. Fang et al.~\cite[Problem 6.1]{FGKLZ}
asked whether the same structural class contains a spectral
maximiser. As they observe, the case of a matching witness follows
from earlier structural results. In particular, a matching in
the decomposition family gives an embedding of a forbidden graph
in a matching joined to a complete $(p-1)$-partite graph: any
additional isolated positions can be put on unused matching edges.
Zhang~\cite[Theorem 1.5]{Zhang} treats this embedding condition.
Theorem 1.4 of the same paper uses a path embedding together with a
second embedding involving matchings on two sides. Our result requires only a single
linear-forest witness. We use the general minimum-degree and spectral
stability estimates of Zhang, rather than his structural theorems
under the stronger embedding hypotheses.

Fang et al.~\cite[Section 6]{FGKLZ} identify the icosahedron as an example
whose decomposition family contains a linear forest but no matching.
Theorem~\ref{newmain} therefore covers this example as well.

In a recent preprint, the author~\cite{Nokhodkar2026} proves that if the join
$K_k\vee T_p(n-k)$ is edge-extremal for all sufficiently large $n$,
then it is the unique spectral extremiser for such $n$, with the stronger conclusion of uniqueness for the icosahedron. That result assumes a prescribed
edge-extremal graph. In contrast, the present theorem assumes a
linear forest in the decomposition family and guarantees a symmetric
maximiser without prescribing its component types.

The linear-forest hypothesis is the natural one for two reasons.
It is exactly the hypothesis under which Simonovits' symmetry theorem
holds for edge extremisers, so Theorem~\ref{newmain} is the precise
spectral counterpart of that theorem. It is also the point at which the
spectral problem differs in kind from the edge problem. The edge count
is linear in the neighbourhoods of single vertices, whereas the leading
correction to the spectral radius contains a quadratic term in the
signed incidences at a vertex (Lemma~\ref{newbudget}). A vertex of
large internal degree can therefore gain more than the linear count
suggests, and a bound on path lengths alone still permits stars of
arbitrarily large order. Controlling such vertices is the main work of
the paper, and the family in Theorem~\ref{sharp28} shows that on the
scale $g(n)/n$ with $g\to\infty$ they genuinely occur among
near-extremal graphs, so the tolerance $C_0/n$ in
Theorem~\ref{near27} cannot be relaxed. The structural results have
concrete consequences. The constant term in $\operatorname{spex}(n,\F)$
becomes the maximum of a finite set of rational numbers, and each
residue class modulo a fixed integer gives a convergent expansion in
powers of $1/n$. For $\F=\{P_4\vee E_4\}$, a family with no matching
in its decomposition family, this yields the constant term $2$ by a
finite case analysis.

Spectral stability in the sense of Nikiforov~\cite{Nik} controls
the number of edits needed to obtain a balanced multipartite graph.
We use its finite-family formulation in Zhang~\cite[Corollary 2.5]{Zhang}.
Even $o(n^2)$ edits may leave vertices with large internal degrees.
To pass from this global estimate to bounded deletion we compare
the spectral effects of changing the neighbourhoods of a few
vertices and of repeating small labelled subgraphs. Once the
internal components are bounded, a quadratic maximisation allows
whole components to be replaced while their external input is fixed.

\subsection{Notation and main results}
All graphs are finite, undirected and simple. Containment means ordinary (not necessarily induced) subgraph containment.
Let $\F$ be finite, $f=\max_{F\in\F}|V(F)|$,
$p=\min_{F\in\F}\chi(F)-1\ge2$, $\alpha=(p-1)/p$ and $q=1/\alpha$.
Write $E_t$ for the edgeless graph on $t$ vertices and $T_p(n)$ for the balanced
complete $p$-partite graph. The decomposition family $\M(\F)$ consists
of minimal $M$ for which $(M\sqcup E_t)\vee T_{p-1}((p-1)t)$ contains
a member of $\F$ for some $t$. Write $\SPEX(n,\F)$ and $\EX(n,\F)$ for the sets of
$n$-vertex $\F$-free maximisers of adjacency spectral radius and edge
count, respectively, and write $\operatorname{ex}(n,\F)$ for the
maximum edge count. Following~\cite[Definition 2.1]{FGKLZ}, a graph belongs to $\D(n,p,\varphi)$ if deletion of at most $\varphi$ vertices
leaves a complete join of $p$ parts of sizes within $\varphi$ of $n/p$,
each composed of copies of one connected graph of order at most
$\varphi$. Copies in each part are isomorphic preserving neighbourhoods
in the deleted set.
Here $\sqcup$ denotes disjoint union, $\vee$ denotes complete join,
$P_s$ is the path on $s$ vertices and $|H|=|V(H)|$.
Minimality is with respect to subgraph inclusion.
Write $\rho(G)$ for the largest adjacency eigenvalue and
$\operatorname{spex}(n,\F)$ for its maximum over $\F$-free graphs of
order $n$. A maximum $p$-cut maximises the number of crossing edges
over partitions into $p$ sides.

We first establish the following spectral counterpart of Simonovits' symmetry theorem. In particular, it answers Problem~6.1 of~\cite{FGKLZ} affirmatively.

\begin{theorem}\label{newmain}
Let $\F$ be finite, $p=\min_{F\in\F}\chi(F)-1\ge2$ and let $\M(\F)$
contain a linear forest. For some $\varphi=\varphi(\F)$ and all
sufficiently large $n$,
$\SPEX(n,\F)\cap\D(n,p,\varphi)\ne\varnothing$.
\end{theorem}

\begin{samepage}
The following stability theorem applies to all nearly extremal graphs and to every maximum $p$-cut.

\begin{theorem}\label{near27}
Under the hypotheses of Theorem~\ref{newmain}, fix $C_0\ge0$.
There are constants $M,n_0$ depending only on $\F,C_0$ such that
every $\F$-free graph of order $n\ge n_0$ satisfying
\[
  \rho(G)\ge\operatorname{spex}(n,\F)-C_0/n
\]
has the following property in every maximum $p$-cut. After deleting
at most $M$ vertices the remaining parts are joined completely, have
orders within $M$ of $n/p$, and have internal components of order
at most $M$. Several component types are allowed.
\end{theorem}
\end{samepage}

The distinction between the two theorems is essential: a maximiser can be chosen with a single component type on each side, whereas the stability theorem permits several types. Theorem~\ref{sharp28} shows that the tolerance $C_0/n$ in the second theorem is sharp in general. Specifically, for a fixed four-member family and any $g(n)\to\infty$, a deficit of $g(n)/n$ permits arbitrarily many disjoint stars of unbounded order within one side of the unique maximum cut.

The structural results also yield a finite rational maximisation for the constant term $\beta$ (Theorem~\ref{finite34}) and an eventual convergent expansion of the form
\[
 \operatorname{spex}(n,\F)=\frac{p-1}{p}n+\beta+
 \sum_{j\ge1}c_{a,j}n^{-j},\quad n\equiv a\pmod{P_0},
\]
where $P_0$ is a fixed positive integer and the coefficients $c_{a,j}$
are rational (Theorem~\ref{period35}). More precisely, for each residue
class a single fixed labelled template, with affine copy counts, attains the
maximum for all sufficiently large $n$ in that class. Thus the structural
theorem yields not only the quantitative refinement
$\operatorname{spex}(n,\F)=\alpha n+\beta+O(n^{-1})$ of the spectral
Erd\H{o}s--Stone--Bollob\'as theorem, but also a convergent description of
all higher-order corrections. For $\F=\{P_4\vee E_4\}$,
Proposition~\ref{p4example} determines $\beta=2$.

\section{Preliminary spectral estimates}\label{sec:setting}

Unless explicitly stated otherwise, let $G\in\SPEX(n,\F)$, $\lambda=\rho(G)$ and
$V_1,\ldots,V_p$ be any maximum $p$-cut. All asymptotics are as
$n\to\infty$ with $\F$ fixed. Estimates are uniform over these graphs
and cuts, with auxiliary parameters fixed before taking the limit.
Assume that $\M(\F)$ contains a linear
forest $L$, and put $h=\max(2,|L|)$, where order means vertex count.
For $v\in V_i$ write $d^+(v)$ for its degree within its part, $d^-(v)$ for the number of non-neighbours outside its part, $D_v=d^+(v)+d^-(v)$ and $b_v=d^+(v)-d^-(v)$.
\paragraph{Convention on uniformity.}
The structural estimates below are proved along an arbitrary sequence of
graphs $G_n$ of increasing order (maximisers, or graphs within
$C_0/n$ of the optimum), each with a maximum $p$-cut, while $\F$, $p$,
$C_0$ and all auxiliary parameters are fixed. Here $o(1)$ denotes a quantity tending to zero along every such
sequence, uniformly over the vertices or finite choices specified in
the estimate. All structural bounds used in the contradiction
arguments are chosen independently of the sequence, as functions of
the fixed parameters only. Thus, if no uniform threshold $n_0$ existed
for a conclusion with these fixed bounds, counterexamples of
arbitrarily large order would give a sequence contradicting that
conclusion. In particular, the bounds on $B$ and $\sum_v D_v/n$ are
given explicitly in Lemma~\ref{newbase} and Auxiliary
Lemma~\ref{tolerant}; the bounds on $C$, the orders $M_1,M_2$ of
Auxiliary Lemma~\ref{recursion}, and the frequency thresholds in the
proofs of Theorems~\ref{newmain} and~\ref{near27} depend only on the
same fixed parameters. When an auxiliary parameter is fixed, any
threshold for the corresponding asymptotic estimate may also depend
on that parameter.

\begin{lemma}\label{cutlemma}
Let $G$ be a graph of order $n$ and let $P=(P_1,\dots,P_p)$ be a
partition with $\big||P_i|-n/p\big|<1$ such that the number of
internal edges plus missing cross pairs with respect to $P$ is at most
$\epsilon n^2$. Then for every maximum $p$-cut $(V_1,\dots,V_p)$ the
number of internal edges plus missing cross pairs is at most
$2\epsilon n^2+p$, and $\big||V_i|-n/p\big|\le\sqrt{2\epsilon}\,n+p$.
\end{lemma}
\begin{proof}
Write $\mathrm{cr}(\cdot)$ for the number of crossing edges and
$\mathrm{pr}(\cdot)$ for the number of cross pairs. Since
$\mathrm{pr}(P)\ge\alpha n^2/2-p/8$, we get
$\mathrm{cr}(P)\ge\alpha n^2/2-\epsilon n^2-p/8$. Let $M=(V_i)$ be a
maximum cut. Then $\mathrm{cr}(M)\ge\mathrm{cr}(P)$, so the internal
edges of $M$ number $e(G)-\mathrm{cr}(M)\le e(G)-\mathrm{cr}(P)\le\epsilon n^2$.
Also $\mathrm{pr}(M)=\alpha n^2/2-\frac12\sum_i(|V_i|-n/p)^2\le\alpha n^2/2$,
whence the missing cross pairs of $M$ number
$\mathrm{pr}(M)-\mathrm{cr}(M)\le\alpha n^2/2-\mathrm{cr}(P)\le\epsilon n^2+p/8$.
Finally $\frac12\sum_i(|V_i|-n/p)^2=\alpha n^2/2-\mathrm{pr}(M)
\le\alpha n^2/2-\mathrm{cr}(M)\le\epsilon n^2+p/8$.
\end{proof}

\begin{lemma}\label{newbase}
There is a bounded set $B$ such that outside $B$ every part admits a
depth-first search (DFS) forest of height at most $h$ in vertices.
Moreover $\sum_v D_v=O(n)$, and outside $B$,
$d^-(v)=O(1+d^+(v))$. For the positive unit Perron vector $x$,
$y_v=\sqrt n x_v=1+qb_v/n+o(1)$ uniformly.
\end{lemma}
\begin{proof}
Zhang~\cite{Zhang},
Lemma 1.3 and Corollary 2.5 apply since $\F$ is finite, $p\ge2$ and
$\lambda\ge\rho(T_p(n))\ge\alpha n-O(1/n)$ by the constant vector.
Thus $G$ is connected, $\delta(G)\ge\alpha n-o(n)$ and $G$ differs
from a balanced Tur\'an graph in $o(n^2)$ edges. By Lemma~\ref{cutlemma}, applied for every fixed $\epsilon>0$, every
maximum cut has $o(n^2)$ internal edges plus missing cross pairs and
parts of order $n/p+o(n)$; hence $\sum D_v=o(n^2)$.
The adjacency matrix differs from the balanced model in operator norm
$o(n)$ by the Frobenius bound. The model has exactly one positive
eigenvalue for large $n$ (its form is nonpositive on the zero-sum subspace, and it has an edge) and
the constant unit vector has quotient $\alpha n-O(1/n)$.
Consequently $\lambda=\alpha n+o(n)$. Let $z$ be the positive unit
Perron vector of the balanced model $H$. Since all other eigenvalues
are nonpositive, every unit vector $u$ satisfies
$u^tA(H)u\le\rho(H)\langle u,z\rangle^2$. Both the constant unit
vector and the nonnegative unit Perron vector of $G$ have model
Rayleigh quotients $\alpha n-o(n)$, the latter by the operator-norm
edit bound. Their inner products with $z$ are therefore $1-o(1)$,
and their Euclidean distance is $o(1)$. Thus $\sum_v(y_v-1)^2=o(n)$.
The eigen-equation and Cauchy--Schwarz give $y_v=q d(v)/n+o(1)$.
Indeed the error in replacing $\sum_{u\in N(v)}y_u$ by $d(v)$
is at most $\sqrt{d(v)}\,\|y-\mathbf1\|_2=o(n)$ independently of $v$.
Since $d(v)=n-|V_i|+b_v$, this proves the stated expansion.

Fix $0<\eta<1/(10pf)$ (by default $\eta=1/(20pf)$) and let $B$ be the set of vertices of own
degree $d^+(v)\ge\eta n$.

\emph{Step 1: $|B|$ is bounded.} By maximality of the cut, a vertex of
$B$ has at least $\eta n$ neighbours in every part (moving it to another
part cannot increase the number of crossing edges). Call an ordered tuple
consisting of $f$ distinct vertices in each part \emph{good} if all its
cross pairs are edges. A vertex $v\in B$ has at least $(\eta n/2)^{pf}$
ordered tuples of neighbours, and each missing cross pair lies in at most
$f^2n^{pf-2}$ tuples (there are $f$ positions for each endpoint),
so at most $o(n^2)\,f^2n^{pf-2}=o(n^{pf})$ of them are
not good. Hence $v$ has at least $\tfrac12(\eta n/2)^{pf}$ good tuples
inside $N(v)$ for large $n$. Let $F_0\in\F$ with $\chi(F_0)=p+1$. Its
colour classes have at most $f$ vertices each. If a good tuple $T$ had
$f$ common neighbours outside $T$, then mapping the first $p$ classes
into the parts of $T$ and the last class into the common neighbours
would embed $F_0$. So every good tuple has fewer than $f$ common
neighbours (no loops, so these lie outside $T$). Counting pairs
$(v,T)$ with $v\in B$ and $T$ a good tuple in $N(v)$ gives
$|B|\cdot\tfrac12(\eta n/2)^{pf}\le f\,n^{pf}$. Thus for all
sufficiently large $n$,
\[
 |B|\le B_\eta:=\lceil 2f(2/\eta)^{pf}\rceil .
\]

\emph{Step 2: DFS height.} For $v\notin B$ the minimum degree gives
$d^-(v)=d^+(v)+(n-|V_i|)-d(v)\le\eta n+o(n)$. Suppose $V_i\setminus B$
contains a copy of $L$, and let $F\in\F$ and $t$ be such that
$F\subseteq(L\sqcup E_t)\vee T_{p-1}((p-1)t)$; at most $f$ vertices
of the join are used. Place the (at most $f$) vertices of $F$ assigned to
$E_t$ on arbitrary unused vertices of $V_i\setminus B$, and then, for each
$j\ne i$, place the vertices assigned to the $j$-th class one at a time
in $V_j\setminus B$, each adjacent to all previously placed vertices in
the other parts. Each step has at most $f$ adjacency requirements, each
excluding at most $\eta n+o(n)$ candidates, so at least
$n/p-f\eta n-o(n)-f-|B|>0$ candidates remain. This embeds $F$, a
contradiction. Since a path on $h$ vertices contains $L$, every DFS
tree of $G[V_i\setminus B]$ has height at most $h$. Each edge joins
comparable vertices, since DFS explores all unvisited neighbours before
returning. Charging each edge to its deeper endpoint (which has fewer
than $h$ ancestors) and counting at most $|B|n$ additional internal
edges incident with $B$ gives the explicit bound
\begin{equation}\label{eq:internal-degree-bound}
 \sum_v d^+(v)\le 2(h-1+B_\eta)n.
\end{equation}

\emph{Step 3: pointwise bound.} Let $v\in V_i\setminus B$ and let
$G'$ arise from $G$ by deleting all edges at $v$ and joining $v$ to all
vertices of $N':=\bigcup_{j\ne i}(V_j\setminus B)$. We claim $G'$ is
$\F$-free. Otherwise a copy $\Phi$ uses $v$, and its neighbours of $v$ lie
in $N'$ (at most $f$ of them). Each of these misses at most
$\eta n+o(n)$ vertices of $V_i$, so some
$w\in V_i\setminus(B\cup V(\Phi))$ is adjacent in $G$ to all of them
(at least $n/p-f(\eta n+o(n))-f-|B|-o(n)>0$ candidates). Replacing $v$
by $w$ gives a copy of a member of $\F$ in $G-v\subseteq G$, a
contradiction.

With the positive unit Perron vector $x$ and $y=\sqrt nx$ we get
$\rho(G)=\lambda\ge\rho(G')\ge x^tA(G')x=\lambda+\tfrac2n y_v(S'-S)$,
where $S'=\sum_{u\in N'}y_u$ and $S=\sum_{u\in N(v)}y_u$, so $S'\le S$.
Let $M_v=N'\setminus N(v)$. Cancelling the common terms
$\sum_{N(v)\cap N'}y_u$ gives
\[
 \sum_{u\in M_v}y_u\le\sum_{u\in N(v)\cap(V_i\setminus B)}y_u
 +\sum_{u\in N(v)\cap B}y_u .
\]
Since $y_u=qd(u)/n+o(1)$ uniformly, the minimum degree bound gives
$y_u\ge1-o(1)$ for all $u$, and trivially $y_u\le q+o(1)$. Hence
for all sufficiently large $n$ we may use the bounds
$1/2\le y_u\le 2q$. Consequently $|M_v|\le4q(d^+(v)+B_\eta)$.
There are at most $B_\eta$ further missing cross pairs incident with
$v$, so
\begin{equation}\label{eq:pointwise-explicit}
 d^-(v)\le 4q d^+(v)+(1+4q)B_\eta,
 \quad v\notin B.
\end{equation}
Summing this inequality, using~\eqref{eq:internal-degree-bound} and
allowing at most $nB_\eta$ missing cross incidences at vertices of
$B$, yields
\begin{equation}\label{eq:K-explicit}
 \sum_v D_v\le K_\eta(0)n,\quad
 K_\eta(C_0):=2(1+4q)(h-1+B_\eta)+(2+4q)B_\eta+2C_0,
\end{equation}
where the notation with $C_0\ge0$ will also be used for near-maximisers
in Auxiliary Lemma~\ref{tolerant}. This establishes the required
pointwise and total bounds with constants independent of the graph
sequence and the cut.
\end{proof}

\begin{lemma}\label{newbudget}
Writing $\Lambda=\lambda-\alpha n$, we have
\[
 \Lambda\le n^{-1}\sum b_v+q n^{-2}\sum b_v^2+o(1).
\]
Consider a fixed finite core $C$ of labelled vertices assigned to sides,
and on side $i$ repeat a fixed nonempty graph $K_i$ with fixed
neighbourhoods in $C$ at each position. Join different ordinary sides
completely. For $w\in C$ let $a_{wi}$ be its adjacent fraction in
$K_i$, $r_{wi}=a_{wi}-{\bf1}_{i\ne s(w)}$, and $z_w=p^{-1}\sum_i r_{wi}$,
where $s(w)$ is its side. With balanced total sizes and bounded
rounding leftovers (ordinary singleton blocks with no core edges),
the spectral excess is at least
\[
 P+o(1),\quad P=\frac2p\sum_i e(K_i)/|K_i|+
 \sum_{w\in C}(2z_w+qz_w^2).
\]
Core edges affect this estimate by only $O(1/n)$.
\end{lemma}
\begin{proof}
Write $Y=\sum y_v$, $Y_i=\sum_{V_i}y_v$, $n_i=|V_i|$ and let $E_v$
be the signed sum of $y$ over own neighbours minus missed cross vertices.
Summing $\lambda y_v=Y-Y_i+E_v$ over parts gives
\[
 \frac{\Lambda}{n+\Lambda}\le 1-p+\lambda\sum_i(\lambda+n_i)^{-1}
 =\sum_i\frac{\sum_{V_i} E_v}{Y(\lambda+n_i)}
\]
by convexity, since $1-p+p\lambda/(\lambda+n/p)=\Lambda/(n+\Lambda)$.
Each signed pair contributes its sign times the sum of its endpoint
weights. Thus $\sum_v E_v=\sum_v b_v y_v$. Since
$|E_v|\le\|y\|_\infty D_v$, we have $\sum_v|E_v|=O(n)$.
Uniformly over the parts,
$(n+\Lambda)/(Y(\lambda+n_i))=1/n+o(n^{-1})$.
Replacing these coefficients by $1/n$ therefore introduces only
$o(1)$ error, regardless of the signs of the part sums. This gives $\Lambda\le\sum_v b_v y_v/n+o(1)$. The uniform error in
Lemma~\ref{newbase} contributes at most $o(1)\sum_vD_v/n=o(1)$.

For the lower bound use weights $1+qz_w$ on the core and $1$ elsewhere.
In the form $A-\alpha n I$ the balanced complete multipartite
baseline contributes $-\alpha n\sum_w(qz_w)^2+O(1)$ since its row sums
are $\alpha n+O(1)$ and its total discrepancy is bounded.
Deviations contribute $2n\sum_i e(K_i)/(p|K_i|)
+2n\sum_w z_w(1+qz_w)+O(1)$. Divide by $n+O(1)$.
\end{proof}

\begin{auxlemma}\label{uniform}
Fix $p$ and a positive integer $\Theta$. Consider test graphs $G_n$
as in Lemma~\ref{newbudget} with core size, block orders, total
number of rounding vertices and deviations of total side sizes
from $n/p$ all at most $\Theta$. The template may vary with $n$.
There is a constant $K_\Theta$ depending only on $p,\Theta$ such that
\[
 \rho(G_n)\ge\alpha n+P(G_n)-K_\Theta/n
\]
for all sufficiently large $n$, where $P(G_n)$ is the test
expression of Lemma~\ref{newbudget} for the current template.
\end{auxlemma}
\begin{proof}
Use the same vector $u$ as in the lower bound above. Its squared
norm is $n+O_{p,\Theta}(1)$ and its entries are bounded by $1+q$.
For the complete multipartite baseline the total discrepancy of
the row sums from $\alpha n$ is $-\sum_i(n_i-n/p)^2$.
The perturbation of the vector is supported on at most $\Theta$
positions, each with row-sum discrepancy at most $\Theta$. Thus the
baseline contributes $-\alpha n\sum_w(qz_w)^2+O_{p,\Theta}(1)$.
Side $i$ has $n/(p|K_i|)+O_{p,\Theta}(1)$ copies. The signed count
from a core vertex $w$ to ordinary vertices is $nz_w+O_{p,\Theta}(1)$.
There are at most $\binom\Theta2$ core pairs. Hence
\[
 u^t(A(G_n)-\alpha n I)u=nP(G_n)+O_{p,\Theta}(1).
\]
Since $|P(G_n)|=O_{p,\Theta}(1)$, division by $\|u\|^2$ proves the claim.
\end{proof}

In particular, for an allowed test and a reference graph of radius
$\lambda\ge\operatorname{spex}(n,\F)-C_0/n$,
\begin{equation}\label{testcap}
 P(G_n)\le \lambda-\alpha n+(K_\Theta+C_0)/n.
\end{equation}
This controls the test error. The approximation to the reference
Perron vector still has a uniform $o(1)$ error, with no rate assumed.

\begin{lemma}\label{safe}
Let $G$ be $\F$-free, let $f=\max_{F\in\F}|V(F)|$ and let
$X\subseteq V(G)$. Let $G'$ be a graph on $(V(G)\setminus X)\cup Y$,
where $Y\cap V(G)=\varnothing$, such that $G'-Y=G-X$. Assume that $G'[Y]$
is the disjoint union of \emph{blocks} $Y_1,\dots,Y_s$ with no edge of
$G'$ between distinct blocks, and that there are isomorphisms
$\theta_b$ of $G'[Y_b]$ onto one fixed graph $Y_0$ of order $k$. Assume
that there is a \emph{supply}: injective maps
$\psi_1,\dots,\psi_N:V(Y_0)\to V(G)\setminus X$ such that
\begin{enumerate}
\item[(S1)] the images of $\psi_1,\dots,\psi_N$ are pairwise disjoint;
\item[(S2)] each $\psi_j$ sends every edge of $Y_0$ to an edge of $G$;
\item[(S3)] for every $z\in V(G)\setminus X$ there are at most $\mu$
 indices $j$ for which $\psi_j(\theta_b(y))z\notin E(G)$ for some
 block $Y_b$ and some $y\in Y_b$ with $yz\in E(G')$.
\end{enumerate}
If $N\ge f(\mu+1)+\min\{s,f\}$, then $G'$ is $\F$-free.
\end{lemma}
\begin{proof}
Suppose a copy $\Phi$ of a member of $\F$ lies in $G'$. Let $Z_0$ be
the set of its vertices outside $Y$, so $|Z_0|\le f$, and let
$Y_{b_1},\dots,Y_{b_t}$ be the blocks it meets, so $t\le\min\{s,f\}$.
Choose indices $j_1,\dots,j_t$ one after another, each different from
the earlier ones, such that $\psi_{j_l}$ has the following property:
its image avoids $Z_0$, and no vertex $z\in Z_0$ is counted in (S3)
for the index $j_l$. By (S1) each vertex of $Z_0$ lies in the image of
at most one map, so at most $f$ indices are excluded for the first
reason. At most $t-1$ indices are used already, and (S3) excludes at
most $\mu$ indices for each of the at most $f$ vertices of $Z_0$.
Hence at most $f+(t-1)+f\mu<N$ indices are excluded, and the choice is
possible. Map $\Phi$ into $G$ by the identity on $Z_0$ and by
$y\mapsto\psi_{j_l}(\theta_{b_l}(y))$ on $V(\Phi)\cap Y_{b_l}$. This is
injective, since the images of distinct maps are disjoint and avoid
$Z_0$. An edge of $\Phi$ inside $Z_0$ lies in $G'-Y=G-X\subseteq G$. An
edge inside a block maps to an edge of $G$ by (S2). An edge between
$y\in Y_{b_l}$ and $z\in Z_0$ is an edge of $G'$, so by the choice of
$j_l$ its image is an edge of $G$. There are no edges of $\Phi$
between distinct blocks. Thus $G$ contains a member of $\F$, a
contradiction.
\end{proof}
In every application the blocks are copies of one bounded graph, the
supply consists of the position-preserving maps onto untouched real
copies with identical labels in the exceptional set, and the new blocks have
no edges to surviving ordinary vertices on their own side.
In particular, the exchange in Theorem~\ref{components33} deletes
the old edges to ordinary ancestors. Consequently, in (S3) the only vertices $z$
for which a required adjacency $yz\in E(G')$ can fail in $G$ are ordinary
vertices $z$ on \emph{other} sides, and for them
$\mu=0$ when ordinary cross edges are complete, and $\mu\le c$ when
each ordinary vertex misses at most $c$ cross vertices, because the
at most $c$ missed vertices meet at most $c$ disjoint copies. Without
this property of the blocks, $\mu$ could be linear in $N$ and the lemma
would not apply.

\section{Deterministic density comparison and the finite core}
\label{stage32}
We prove the core bound by making one deterministic choice per side.
Only the sparse-deviation and test-graph estimates of
Lemmas~\ref{newbase} and~\ref{newbudget} are used.
Write $L=\bigsqcup_j P_{s_j}$ and $r=\tau(L)=\sum_j\lfloor s_j/2\rfloor$.
Indeed alternate edges give a matching and even positions a cover.
Here $r\ge1$ by chromatic number and $|L|\le f$ by minimality.

\paragraph{Finite data.}
Fix $\sum_v D_v\le Kn$ and disjoint bounded sets $W,T$ with $W\supseteq B$.
Put $U=V\setminus(W\cup T)$, $\delta=\max_U D_v/n$ and
$\sigma=\sum_T D_v/n$. In each ordinary side $U\cap V_i$ run DFS.
Process it upwards, returning from each child a connected piece
containing its root. Output equal child pieces in bundles of $f$,
returning the parent with all ungrouped pieces. Equality records the
rooted induced graph and the exact adjacencies of each position to
$W$ and to the ordered path of strict ancestors through the parent.
At a dummy parent do the same for the tree remainders with empty
ancestor path, discarding the final residue.

\begin{auxlemma}\label{recursion}
Suppose $|W|\le w$ and output groups of $g(j)$ equal returned
pieces of order $j$, where $g$ is nondecreasing, integer valued
and at least two. Set
\[
 N_w(b)=(h+1)\sum_{j=1}^b j\,2^{\binom j2+j(w+h)},\quad b_0=1,\quad b_{s+1}=1+(g(b_s)-1)b_sN_w(b_s),\quad
 M_w(g)=b_h.
\]
Every returned or output piece has order at most $M_w(g)$ and the
discard on each side has order at most $b_h-1$.
\end{auxlemma}
\begin{proof}
The type of a labelled graph of order $j$ is specified by its root,
its adjacency bits, the ancestor list length and its incidence bits
to the ordered labels and ancestors. Numbering the positions can
only overcount types, giving the bound $N_w(b)$ for orders at most
$b$. If all child remainders have order at most $b_s$, fewer than
$g(b_s)$ of each type remain after grouping. They and the parent
therefore have total order at most $b_{s+1}$. Since $g\ge2$ and
$N_w\ge1$, we have $b_{s+1}\ge1+b_s$, so the sequence is strictly
increasing and a bound $b_s$ for children remains valid at every
later level. A leaf returns one
vertex, so a tree of height at most $h$ (in vertices) returns at most
$b_{h-1}$ vertices. The dummy parent adds no vertex, giving the discard bound.
\end{proof}

For the first pruning use $M_1=M_w(f)$, where $f$ denotes the
constant group size and $w$ may be taken to be $|W|$.

For a bundle $a$ on side $i$ let $J_a$ be one piece, $A_a$ its
common ancestor list, and $P_a$ the union of its $f$ pieces.
Use the following data, with $s(w)$ the side of $w$:
\[
 \ell_{av}=\frac{|N(v)\cap J_a|}{|J_a|},\quad
 d_a=\frac{e(J_a)}{|J_a|}+\sum_{v\in A_a}\ell_{av},\quad
 R_a=(\ell_{aw}-{\bf1}_{s(w)\ne i})_{w\in W},\quad
 H_a=\sum_{v\in A_a}\ell_{av}^2 .
\]
Here $d_a\le h$ by charging edges to deeper endpoints.
Write $x^0_{ia}=|P_a|/\sum_{b\ {\rm on}\ i}|P_b|$ and
$\bar R_i=\sum_a x^0_{ia}R_a$. The denominator is $n/p+o(n)$.
\begin{auxlemma}\label{account}
If $I$ counts internal edges on $U$, then
$I=\sum_a|P_a|d_a+O(1)$, where the sum runs over all sides.
\end{auxlemma}
\begin{proof}
At every node, first process all descendants. The vertices returned
to its parent are precisely the vertices of its subtree still present.
This invariant follows by induction: each output removes entire
returned child pieces and the parent retains all remaining ones.
An edge has comparable endpoints in the DFS order. When its deeper
endpoint first leaves, the higher endpoint is either in the same
piece or on its strict ancestor list. Indeed no vertex leaves before
a descendant unless both leave together. Distinct siblings have no
edge between their subtrees. Hence the number charged to one departing
piece is $e(J_a)+\sum_{v\in A_a}|N(v)\cap J_a|$, identical in all
$f$ copies. Only edges with both endpoints in the bounded final
discard are missing from this count.
\end{proof}
Each label in $W$ has at most $O(|W|+|T|+1)$ unrecorded incidences,
where the constant includes the bounded discard. By Auxiliary Lemma~\ref{account}, normalising gives
\[
 I/n=p^{-1}\sum_{i,a}x^0_{ia}d_a+o(1),\quad
 (b_w/n)_{w\in W}=p^{-1}\sum_i\bar R_i+o(1).
\]

\paragraph{Compatibility.}
Two bundles on different sides conflict if $P_a\cup A_a$ is not
complete to $P_b$ or $P_b\cup A_b$ is not complete to $P_a$.
No edge between ancestor lists is required. Write $\chi_{ab}$ for
this indicator. For any nonnegative side weights summing to one on
each side let
\[
 \mathcal B(x)=\sum_{i<j}\sum_{a\ {\rm on}\ i,\ b\ {\rm on}\ j}
          \chi_{ab}x_{ia}x_{jb}.
\]
Then $\mathcal B(x^0)\le c(|W|)\delta$ with, for example,
$c(|W|)=2p^2(p-1)fM_1(fM_1+h)$ for large $n$. Indeed in the directed
test from $P_a\cup A_a$ to $P_b$, each of at most $fM_1+h$ vertices
excludes at most $\delta n$ target bundles by disjointness of the
$P_b$, each of weight at most $2pfM_1/n$. Sum over ordered side pairs.
This uses no bound on the number of lists containing one ancestor.

\begin{auxlemma}\label{promote}
On each side $i$, choose $f$ pairwise disjoint copies of a fixed
nonempty graph $J_{a_i}$, with identical positionwise labels in $W$
and in a common list $A_{a_i}$ of vertices on that side in $U$.
The pieces avoid $W$ and all selected lists. Write $P_{a_i}$ for
the union of the copies, and define $d_{a_i},R_{a_i},H_{a_i}$ as above.
Assume that $P_{a_i}\cup A_{a_i}$ is complete to $P_{a_j}$ for every
ordered pair $i\ne j$. The copies need not arise from the first
pruning procedure. Form an independent core consisting of $W$ and
the selected lists. On side $i$
take any number of disjoint copies of $J_{a_i}$, with their recorded
labels in $W$ and in $A_{a_i}$. Join each promoted ancestor to all
ordinary copies on other sides and join ordinary sides completely.
Allow additional singletons with ordinary cross edges only.
The resulting graph is $\F$-free. Its test value for balanced sizes
with bounded rounding is
\[
 \frac2p\sum_i d_{a_i}+\sum_{w\in W}(2z_w+qz_w^2)
 +\frac q{p^2}\sum_iH_{a_i},\quad z=p^{-1}\sum_i R_{a_i}.
\]
\end{auxlemma}
\begin{proof}
The selected lists lie in disjoint sides of $U$, avoid $W$ and
are disjoint from all selected pieces. Fix the images of their
vertices and of $W$ at the corresponding original vertices. A
putative forbidden copy meets at most $f$ ordinary blocks on each
side, counting each used singleton as a block. Assign distinct real
pieces of the selected bundle to those blocks. Use the recorded
isomorphisms on used positions. Each singleton receives its own
unused real piece and is mapped to any position therein. It has no
core neighbours or same-side ordinary neighbours, so compatibility
supplies all its required incidences.
The map is injective. Every required edge inside a piece and every
required incidence with $W$ or a same-side ancestor is recorded.
Compatibility supplies both ordinary cross edges and edges from
opposite ancestors. No edge is required between core vertices.
This embeds a forbidden graph in $G$. For the value, a promoted
ancestor $v$ on side $i$ has deviation $\ell_{a_i v}/p$.
Its linear contribution is included in $2d_{a_i}/p$ and its
quadratic contribution in $qH_{a_i}/p^2$. Apply Lemma~\ref{newbudget}.
\end{proof}

\paragraph{Initial and terminal estimates.}
Give the bundles arbitrary nonnegative costs $c_{ia}$ and put
$E_0=\sum_{i,a}x^0_{ia}c_{ia}$. For each side let $x_i$ be a probability vector on its bundles, and set
$z=p^{-1}\sum_{i,a}x_{ia}R_a$. Choose
$\kappa_{\mathrm c}=1+2h+qh/p+(2+q)|W|$ and define the initial potential
\[
 \Psi(x)=\frac2p\sum_{i,a}x_{ia}d_a+
 \sum_{w\in W}(2z_w+qz_w^2)
 -\kappa_{\mathrm c}\mathcal B(x)-\sum_{i,a}x_{ia}c_{ia}.
\]
For a complete choice $\omega=(a_1,\ldots,a_p)$ write $P(\omega)$
for the expression in Auxiliary Lemma~\ref{promote}, evaluated
algebraically even for conflicting choices. Let
$N_{\mathrm c}(\omega)=\sum_{i<j}\chi_{a_i a_j}$ and $\operatorname{Cost}(\omega)=\sum_i c_{ia_i}$.

\begin{auxlemma}\label{endpoints}
With the preceding notation,
\[
 \Psi(x^0)\ge\Lambda-(2+q)\sigma-
 (qK+\kappa_{\mathrm c}c(|W|))\delta-E_0-o(1).
\]
Every complete choice also satisfies
\[
 P(\omega)-\kappa_{\mathrm c}N_{\mathrm c}(\omega)\le\Lambda+o(1).
\]
For a conflicting choice, the left-hand side is at most $-1$. The errors are uniform in the costs.
\end{auxlemma}
\begin{proof}
To see this, drop the negative contributions of missing pairs
inside $U$. Pairs incident with $T$ contribute at most $2\sigma$
to the linear term, and pairs inside $W$ contribute $O(|W|^2/n)$.
Thus $n^{-1}\sum_v b_v\le 2I/n+2\sum_w z_w^0+2\sigma+o(1)$,
where $z^0=p^{-1}\sum_i\bar R_i$: each signed $W,U$ pair contributes
twice. The square terms satisfy
$\sum_T b_v^2/n^2\le\sigma$, since $|b_v|\le D_v\le n$, and
$\sum_U b_v^2/n^2\le\delta\sum_U D_v/n\le K\delta$, since
$D_v\le n\delta$ on $U$.
The coefficient of $\delta$ is therefore independent of the bound on $|T|$.
For $W$ the estimate $b_w/n=z_w^0+o(1)$ gives the remaining
square terms. Substituting the internal edge count and
$\mathcal B(x^0)\le c(|W|)\delta$ in Lemma~\ref{newbudget}
gives the initial inequality.

At the terminal point $d_a,H_a\le h$ and $|z_w|\le1$, so
$P(\omega)\le \kappa_{\mathrm c}-1$. A conflict costs at least $\kappa_{\mathrm c}$.
For a compatible tuple Auxiliary Lemma~\ref{promote} gives an
allowed graph on $n$ vertices with balanced total side sizes
and fewer than $|J_{a_i}|$ rounding vertices on side $i$.
The promoted core has at most $|W|+ph$ vertices.
The templates have uniformly bounded core, block orders, rounding
allowance and size deviations, so one fixed $\Theta$ suffices in
Auxiliary Lemma~\ref{uniform}. Equation~\eqref{testcap} gives
$P(\omega)\le\Lambda+(K_\Theta+C_0)/n$, with $C_0=0$ here.
The same terminal estimate therefore applies to a reference graph
within $C_0/n$ of the optimum once its preliminary estimates have been
established. In the conflict case use $\Lambda\ge-o(1)$.
For fixed bounds on $|W|$ and $|T|$, the initial remainder is
uniform by the preliminary estimates and the bounded discard. Its
rate may depend on the bound on $|T|$, but the coefficient of
$\delta$ does not. The terminal remainder is uniform by Auxiliary
Lemma~\ref{uniform}. Neither remainder depends on the costs.
\end{proof}

\begin{theorem}\label{det32}
For the costs above, set $A(|W|)=qK+\kappa_{\mathrm c}c(|W|)$.
There is a deterministic selection
$a_i$, one per side, for which
\begin{equation}\label{d32}
\frac{q}{p^2}\sum_i\big(\|R_{a_i}-\bar R_i\|^2+H_{a_i}\big)
       +\sum_i c_{ia_i}\le (2+q)\sigma+A(|W|)\delta+E_0+o(1).
\end{equation}
If the right side is $o(1)$, the selection is compatible, costs
$o(1)$ in total, and its test value is $\Lambda+o(1)$.
The constant $A$ is independent of the bound on $|T|$.
\end{theorem}
\begin{proof}[Proof by finite averaging]
Let $\mathcal A_i$ denote the bundles on side $i$ and put
$\Omega=\prod_i\mathcal A_i$. For $\omega=(a_1,\ldots,a_p)$ set
$\mu(\omega)=\prod_i x^0_{ia_i}$. These weights sum to one.
Write $\langle g\rangle=\sum_{\omega\in\Omega}\mu(\omega)g(\omega)$.
With $z(\omega)=p^{-1}\sum_iR_{a_i}$ and $z^0=p^{-1}\sum_i\bar R_i$,
\[
 \langle z\rangle=z^0,\quad
 \langle\|z\|^2\rangle
 =\|z^0\|^2+\frac1{p^2}\sum_{i,a}x^0_{ia}\|R_a-\bar R_i\|^2.
\]
Indeed each mixed inner product of centred vectors from two
distinct sides has zero average, by factorisation of $\mu$.
Define
\[
\begin{aligned}
 V(\omega)&=\frac q{p^2}\sum_i
          \big(\|R_{a_i}-\bar R_i\|^2+H_{a_i}\big),\\
 \Xi(\omega)&=P(\omega)-\kappa_{\mathrm c}N_{\mathrm c}(\omega)-\operatorname{Cost}(\omega)-V(\omega).
\end{aligned}
\]
Since $\langle N_{\mathrm c}\rangle=\mathcal B(x^0)$ and $\langle\operatorname{Cost}\rangle=E_0$,
the square identity and cancellation of the $H$ terms yield
$\langle\Xi\rangle=\Psi(x^0)$. Choose the first maximiser
$\omega_*$ of $\Xi$ in a fixed ordering. For every tuple,
$P-\kappa_{\mathrm c}N_{\mathrm c}\le\Lambda+o(1)$ by Auxiliary Lemma~\ref{endpoints}. Consequently
\[
 V(\omega_*)+\operatorname{Cost}(\omega_*)\le
 \Lambda+o(1)-\Xi(\omega_*)\le
 \Lambda+o(1)-\Psi(x^0).
\]
This proves~\eqref{d32}. The $o(1)$ terms come only from
Auxiliary Lemma~\ref{endpoints}, where they are uniform over all
tuples and may depend on $p,\F$ and the fixed bounds on $|W|,|T|$;
the averaging therefore does not enlarge them.
If the right side of~\eqref{d32} tends
to zero, then $\Xi(\omega_*)\ge\Lambda-o(1)$ rules out a conflict.
Since $P(\omega_*)\ge\Xi(\omega_*)$, the remaining assertions follow.
\end{proof}

\begin{corollary}\label{core32}
Mark the $r-1$ largest own degrees in each $V_i\setminus B$.
For their union with $B$, denoted by $C$, one has
$|C|\le |B|+p(r-1)$ and $\max_{v\notin C}D_v=o(n)$ uniformly.
\end{corollary}
\begin{proof}
Suppose $r$ vertices outside $B$ on one side have own degree at
least $\epsilon n$, with $\epsilon>0$ fixed. For any bounded $W$ containing $B$ and these $r$ vertices, and
any bounded $T$ disjoint from $W$, run the first pruning.
Every bundle on this side misses one of these $r$ labels entirely. Otherwise
assign the labels to the even positions of the paths of $L$, using
a distinct piece for each odd position. In an interior piece join
neighbours of the two consecutive labels by a path, possibly one
vertex. End pieces need one neighbour and isolated vertices any
position. At most $|L|\le f$ pieces are needed. The pieces are disjoint and avoid the labels.
Each connecting path uses at least one vertex for its odd position,
so the resulting paths have orders at least the prescribed ones.
Truncating each to the required order gives $L$ outside $B$,
a contradiction. Hence for every bundle $a$ on this side at least one
of these $r$ labels, say $w$, has no neighbour in $J_a$; since $w$
lies on side $i$, this means $R_{a,w}=0$. On the other hand,
$\bar R_{i,w}\ge\epsilon/2$ for large $n$: the vertex $w$ has own
degree at least $\epsilon n$, only $O(1)$ vertices of its side lie
outside the bundles, and the bundles on side $i$ cover $n/p+o(n)$
vertices. Therefore $\|R_a-\bar R_i\|^2\ge\epsilon^2/4$ for every
bundle $a$, in particular for the selected one, and the left side
of~\eqref{d32} is at least $\gamma=q\epsilon^2/(4p^2)$.

Use zero costs. Replace $A$ by its nondecreasing upper envelope
on the nonnegative integers. Let $B_*=B_\eta=\lceil 2f(2/\eta)^{pf}\rceil$ with $\eta=1/(20pf)$ as in
Lemma~\ref{newbase},
$\nu=1+\lceil4K(2+q)/\gamma\rceil$ and $a_0=\epsilon$.
For $0\le j<\nu$ put $A_j=A(B_*+\lceil K/a_j\rceil)$ and choose
\[
 0<a_{j+1}<\min\{a_j/2,\gamma/(4A_j)\}.
\]
These $\nu+1$ thresholds are fixed before $n$ tends to infinity.
The $\nu$ disjoint intervals $[a_{j+1},a_j)$ capture total mass
at most $K$ when each $v\notin B$ contributes $D_v/n$ at its
own value. One interval therefore has mass at most
$K/\nu<\gamma/(4(2+q))$. Use the vertices outside $B$ in this interval as $T$
and take $W=B\cup\{v:D_v/n\ge a_j\}$. Both sets are bounded for
fixed $\epsilon$, and $\delta\le a_{j+1}$. This gives
$\gamma\le\gamma/2+o(1)$, impossible. The marks do not depend on
$\epsilon$, so Lemma~\ref{newbase} finishes the proof.
\end{proof}

\paragraph{Why both directions of compatibility matter.}
Consider opposite sides each consisting of $m$ stars with $m$ leaves.
Omit just the edges from one leaf $u$ on the first side to all $m$
centres on the other. The maximum deviation is $O(m)=o(n)$, but
a leaf bundle containing $u$ conflicts with every opposite leaf
bundle through its parent. Thus one cannot start from an arbitrary
bundle and count only its outgoing misses. This example tests the
selection rule and is not asserted to be extremal.

\section{Bounded internal components}
\label{stage33}
\begin{auxlemma}\label{tolerant}
Fix $C_0\ge0$. For any $\F$-free graph $G$ satisfying
$\lambda=\rho(G)\ge\operatorname{spex}(n,\F)-C_0/n$, the estimates of
Lemmas~\ref{newbase} and~\ref{newbudget}, Theorem~\ref{det32} and
Corollary~\ref{core32} hold in every maximum $p$-cut, with constants
allowed to depend on $C_0$.
\end{auxlemma}
\begin{proof}
Use a nonnegative top eigenvector $y$ with $\|y\|^2=n$.
The spectral lower bound is still $\alpha n-O(1/n)$. We use only
Corollary 2.5 of Zhang~\cite{Zhang} at this point. It applies to every
$\F$-free graph with $\rho>(\alpha-\delta)n$, without any minimum degree
hypothesis, and shows that $G$ differs from $T_p(n)$ in at most
$\epsilon n^2$ edges for every fixed $\epsilon>0$ and large $n$. We
derive the following from this edit bound.
\begin{equation}\label{eq:tolerant-eig}
\lambda=\alpha n+o(n),\quad \sum_v(y_v-1)^2=o(n),\quad
y_v=\frac{d(v)}{\lambda}+o(1)=O(1)\ \text{uniformly}.
\end{equation}
Fix $\epsilon>0$ and let $n$ be large. By the corollary there is a
balanced complete $p$-partite graph $H$ on $V(G)$ with parts
$P_1,\dots,P_p$, not necessarily the given maximum $p$-cut, such
that $A(G)=A(H)+E$, where $E$ is a symmetric matrix with entries in
$\{0,\pm1\}$ and at most $2\epsilon n^2$ nonzero entries. Hence
$\|E\|_2\le\|E\|_F\le\sqrt{2\epsilon}\,n$. Put $\hat y=y/\sqrt n$, so that
$\hat y\ge0$ and $\|\hat y\|=1$, and put $e=\mathbf 1/\sqrt n$,
$s_i=\sum_{v\in P_i}\hat y_v$ and $t=\sum_is_i\ge0$. Then
\[
 \hat y^tA(H)\hat y=t^2-\sum_is_i^2\le\Bigl(1-\frac1p\Bigr)t^2
 \le\alpha n,
\]
by the Cauchy--Schwarz inequality used twice, first as
$\sum_is_i^2\ge t^2/p$ and then as $t^2\le n\|\hat y\|^2=n$.
On the other hand $\lambda=\hat y^tA(G)\hat y=\hat y^tA(H)\hat y+\hat y^tE\hat y$
and $|\hat y^tE\hat y|\le\sqrt{2\epsilon}\,n$. Together with
$\lambda\ge\alpha n-O(1/n)$ this gives
\[
 \alpha n-\sqrt{2\epsilon}\,n-O(1/n)\le\lambda\le\alpha n+\sqrt{2\epsilon}\,n,
 \quad
 \alpha t^2\ge\hat y^tA(H)\hat y\ge\alpha n-2\sqrt{2\epsilon}\,n-O(1/n).
\]
The first relation shows $\lambda=\alpha n+o(n)$ as $\epsilon\to0$. The
second gives $t^2\ge n(1-a)$ with $a=\alpha^{-1}(2\sqrt{2\epsilon}+O(n^{-2}))$.
Since $\sqrt{1-a}\ge1-a$ for $0\le a\le1$,
\[
 \|\hat y-e\|^2=2-\frac{2t}{\sqrt n}\le2-2\sqrt{1-a}\le2a,
 \quad\text{so}\quad
 \sum_v(y_v-1)^2=n\|\hat y-e\|^2\le 2an=O(\sqrt\epsilon)\,n
\]
for large $n$, and this is $o(n)$ because $\epsilon$ is arbitrary. Finally
the eigen-equation $\lambda y_v=\sum_{w\in N(v)}y_w$ gives
$y_v=d(v)/\lambda-\lambda^{-1}\sum_{w\in N(v)}(1-y_w)$, and
by the Cauchy--Schwarz inequality
$|\sum_{w\in N(v)}(1-y_w)|\le\sqrt n\bigl(\sum_w(y_w-1)^2\bigr)^{1/2}=o(n)$.
As $\lambda\ge\alpha n/2$ we get $y_v=d(v)/\lambda+o(1)$ uniformly in $v$,
and $d(v)/\lambda\le n/\lambda\le2/\alpha$, so $y_v=O(1)$. This
proves~\eqref{eq:tolerant-eig}, and no minimum degree hypothesis was
used. Now apply Lemma~\ref{cutlemma} to the balanced partition
$(P_i)$ and the edit bound of Zhang's corollary. In the given
maximum $p$-cut $(V_i)$, as in every maximum $p$-cut, the parts have
$n/p+o(n)$ vertices and
$\sum D_v=o(n^2)$. Put $a_n=n^{-2}\sum_v D_v$ and
$\epsilon_n=\sqrt{a_n}+n^{-1}$. The number of vertices with
$D_v>\epsilon_n n$ is at most $a_n n/\epsilon_n=o(n)$.
Call the remaining vertices good. Replace any vertex
$v$ by one joined to exactly these good vertices across. Any
forbidden image reroutes to an unused good vertex on its side since
only $f\epsilon_n n+f$ candidates are excluded. Write $g'$ for
the new neighbour sum, uniformly $\alpha n+o(n)$ by Cauchy--Schwarz.
Neither this replacement nor the estimate for $g'$ uses a minimum-degree
hypothesis. The choice $z_v=g'/\lambda$ maximises the quadratic
$2g's-\lambda s^2$, so it does not require positivity of $y_v$ in
advance. With $z$ equal to $y$ except for this coordinate we obtain
\[
 \lambda((g'/\lambda)^2-y_v^2)
 =z^t(A(G')-\lambda I)z\le(C_0/n)(n+O(1)).
\]
Indeed the original terms involving $v$ contribute
$2y_v\lambda y_v-\lambda y_v^2=\lambda y_v^2$, whereas the new
terms contribute $(g')^2/\lambda$. The other terms agree, and
$\|z\|^2=n+O(1)$. Now $g'/\lambda=1+o(1)$, so $y_v^2\ge1-o(1)$.
Thus $y_v\ge1-o(1)$ and the minimum degree bound follows.
Return to the three steps of Lemma~\ref{newbase}. Step~1 still gives
$|B|\le B_\eta$, and Step~2, with the minimum degree just proved, gives
the DFS height bound and~\eqref{eq:internal-degree-bound}. In Step~3
the same replacement is allowed. The Rayleigh quotient now gives
$S'-S\le C_0/(2y_v)$. Since $1/2\le y_u\le2q$ holds uniformly for all
large $n$, cancelling the common terms as before yields
\[
 |M_v|/2\le 2q(d^+(v)+B_\eta)+C_0.
\]
Adding the at most $B_\eta$ missing incidences to the exceptional set
gives
\begin{equation}\label{eq:tolerant-pointwise}
 d^-(v)\le4q d^+(v)+(1+4q)B_\eta+2C_0,\quad v\notin B.
\end{equation}
Summation gives $\sum_vD_v\le K_\eta(C_0)n$ with exactly the constant
in~\eqref{eq:K-explicit}. Thus the $K$ in Section~\ref{stage32} may be
chosen to be $K_\eta(C_0)$, uniformly over all reference graphs and
cuts. The expansion of the weights follows
from~\eqref{eq:tolerant-eig}, the part sizes and the identity
$d(v)=n-|V_i|+b_v$. The proof of Lemma~\ref{newbudget} then applies
without change. In the terminal estimate of Auxiliary
Lemma~\ref{endpoints}, a compatible test has
$P(\omega)\le\Lambda+(K_\Theta+C_0)/n$ by~\eqref{testcap}; the conflict
estimate uses $\Lambda\ge-O(1/n)$. The extra $C_0/n$ is uniform and
absorbed in $o(1)$. No other use of exact extremality is made in the
selection or core argument. This proves the applicability of
Section~\ref{stage32}, including the core bound.
\end{proof}

The first pruning already yields a compatible selection with many
copies and no ancestors. We record this separately, since it is used
both below and in Theorem~\ref{finite34}.

\begin{lemma}\label{selection}
Fix $C_0\ge0$, let $G$ be as in Auxiliary Lemma~\ref{tolerant}, take
$C$ from Corollary~\ref{core32} in a maximum $p$-cut, and run the
first pruning with $W=C$ and $T=\varnothing$. Put
$\delta=\max_{v\notin C}D_v/n$ and
$m_n=\lceil\sqrt{n(1+n\delta)}\rceil$.
Then $\delta=o(1)$, $m_n=o(n)$, $1+n\delta=o(m_n)$, and for all large
$n$ there are pieces $K_1,\ldots,K_p$, one on each side, such that:
\begin{enumerate}
\item the selected pieces are compatible, their test value is
$\Lambda+o(1)$, and the selected label vector $z$ satisfies
$z_w=b_w/n+o(1)$ for $w\in C$;
\item each $K_i$ is connected, has order at most $M_1=M_w(f)$, where
$w$ is a fixed bound for $|C|$,
and has at least $m_n$ disjoint real copies with identical labels in $C$;
\item all ancestor lists of the selected bundles are empty.
\end{enumerate}
\end{lemma}
\begin{proof}
By Corollary~\ref{core32}, $\delta=o(1)$; the stated properties of
$m_n$ follow. Within each side charge
cost one to a bundle if its type occurs in fewer than $m_n$ bundles,
and zero otherwise. The type includes the ordered ancestor pattern,
never the identities of the ancestors. There are boundedly many
types and each bundle has size at most $fM_1$, so $E_0=O(m_n/n)=o(1)$.
The right side of~\eqref{d32} is therefore $o(1)$, so
Theorem~\ref{det32} gives compatible pieces $K_i=J_{a_i}$ with test
value $\Lambda+o(1)$ and total cost $o(1)$. Since costs are integers,
the total cost is zero for large $n$, which gives the required
$m_n$ copies. Moreover, the left side of~\eqref{d32} is $o(1)$, so
$z_w=b_w/n+o(1)$. Its terms $H_{a_i}$ also tend to zero; hence all
ancestor lists are empty, since otherwise the root edge to the parent
gives $H_{a_i}\ge1/M_1^2$. Connectedness and the order bound follow
from the construction of the pieces and Auxiliary
Lemma~\ref{recursion}.
\end{proof}

\begin{theorem}\label{components33}
For every fixed $C_0\ge0$ and every graph as in Auxiliary
Lemma~\ref{tolerant}, take $C$ from Corollary~\ref{core32} in any
maximum $p$-cut. Every component of every $G[V_i\setminus C]$ has
order bounded solely in terms of $\F$ and $C_0$.
\end{theorem}
\begin{proof}
All ordinary weights outside $C$ are $1+o(1)$ uniformly, by
Corollary~\ref{core32} and Lemma~\ref{newbase}.

\paragraph{The supply of copies.}
Let $\delta$, $m_n$, $K_1,\ldots,K_p$ and $z$ be as in
Lemma~\ref{selection}. A copy used as a template is a returned piece, not necessarily
an entire component: it may have edges to vertices output at earlier
stages of the first pruning. Its induced graph and its labels in $C$
are recorded exactly. Such external edges of a real supply copy are
harmless because the maps in Lemma~\ref{safe} are only required to
preserve edges. In the replacement graph no new block is joined to
surviving ordinary vertices of its own side, including old ancestors.
Thus no adjacency to such a vertex needs to be reproduced by a supply
map. For any bounded set of previously fixed ordinary
vertices across, at most $O(n\delta)$ copies fail adjacency and
$O(1)$ more meet any bounded set to be avoided. Hence there are
enough copies for every bounded request below.
For $u$ fixed ordinary vertices on other sides and $v$ positions
to avoid, at least $m_n-u n\delta-v$ copies remain. Disjointness
ensures each missed position excludes at most one copy. This bound
tends to infinity for every fixed $u,v$.

\paragraph{First output in a second pruning.}
Restore the original DFS forest on $U$ with every vertex present.
The first pruning supplies templates only. Process the restored
forest in postorder with the following group size for child order $b$:
\[
 t(b)=1+\lceil C_0pb/q\rceil,\quad
 \Gamma(b)=\max\{f,M_1t(b)\}.
\]
Fix a constant $w$ bounding $|C|$. Auxiliary Lemma~\ref{recursion}
applies with $M_1=M_w(f)$ and then $M_2=M_w(\Gamma)$, in this order.
Both bounds are independent of $n$. Defer the dummy step to the
end. Suppose a non-dummy output occurs, and let $u$ be the first node in
postorder at which one does; its output pieces $J$ are siblings of
common order $b$ on a side $i$. No output occurred at any earlier node,
so every node below $u$ returned its full subtree, and at each such node,
for every order $j$, fewer than $\Gamma(j)$ child pieces of any one
type existed (otherwise an output would have occurred there). Thus the
hypotheses of Auxiliary Lemma~\ref{recursion} hold for the subtrees
below $u$, and $b\le M_2$. Use $f$ of them in a test instead
of $K_i$, promoting their common ancestors. On the other sides,
choose $f$ copies of the templates successively from the supply just
proved. Require adjacency to the siblings, their ancestors and
already selected pieces across. No proper descendant of the
chosen siblings has been removed. Each sibling is a full DFS subtree,
with no edges
to the others and all external same-side ordinary neighbours on
the ancestor list. The requests in the test have bounded size,
including $fb$ sibling vertices and at most $h$ ancestors.
Auxiliary Lemma~\ref{promote} uses only the recorded labels and
the cross adjacencies, so it applies to these copies as well.

Write $a_w(J)=|N(w)\cap J|/|J|$,
$V(J)=e(J)/|J|+\sum_{w\in C}y_w a_w(J)$ and $\ell_v$ for the
incidence fractions of $J$ at its ancestors. Subtract the selected
test value from the new one. Since $1+qz_w=y_w+o(1)$, the result is
\[
 \frac2p\left(V(J)-V(K_i)+\sum_v\ell_v\right)
 +\frac q{p^2}\left(\sum_{w\in C}(a_w(J)-a_w(K_i))^2
                      +\sum_v\ell_v^2\right)\le o(1).
\]
The parent square is at least $1/b^2$.
Indeed for $\Delta_w=a_w(J)-a_w(K_i)$ the change in
$2z_w+qz_w^2$ is $2(1+qz_w)\Delta_w/p+q\Delta_w^2/p^2$.
Equation~\eqref{testcap} bounds the new value by $\Lambda+O(1/n)$
with $\Theta$ chosen to dominate $|C|+h$, $M_1,M_2$ and the total
rounding allowance $p\max(M_1,M_2)$. The selected value equals
$\Lambda+o(1)$. There are boundedly many labels, each change in
incidence has modulus at most one, and the error in replacing
$1+qz_w$ by $y_w$ is uniform. Consequently
\[
 V(K_i)-V(J)-\sum_v\ell_v \ge \frac{q}{2pb^2}-o(1).
\]

Put $k=|K_i|$. Replace $kt(b)$ siblings by $bt(b)$ copies of $K_i$
with exact core labels, complete to ordinary vertices across and
no other ordinary external edges. There are $kt(b)b$ positions
on either side of this exchange, and $kt(b)\le \Gamma(b)$ since $k\le M_1$.
Call the new graph $G''$ and let $X$ be the exchanged set of $kt(b)b$
siblings' vertices. We apply Lemma~\ref{safe} to $G''$ with the $bt(b)$
new copies of $K_i$ as blocks. They are pairwise nonadjacent, and
their only edges to the rest of $G''$ run to the core, by exact
labels, and to ordinary vertices across. As supply take the
position-preserving maps onto those real copies of $K_i$ from the
first pruning that are disjoint from $X$. Then (S1) holds since the
copies are disjoint, and (S2) since extra edges of the original copy
are harmless. For (S3) a core vertex $z$ causes no failure, because
the labels are exact. An ordinary vertex $z$ across misses at most
$D_z\le\delta n$ vertices, hence spoils at most $n\delta$ disjoint
copies, so we may take $\mu=n\delta$ (an integer by the definition of $\delta$). No condition arises for same-side ordinary
vertices, since the new blocks have no edges to them. The number of
supply maps is at least $m_n-kt(b)b$ and
$m_n-kt(b)b\ge f(n\delta+1)+f$ for large $n$, because
$1+n\delta=o(m_n)$ and $m_n\to\infty$. Hence $G''$ is $\F$-free.

Identify the old and new positions by any bijection and keep
the weights $y$ on the positions fixed. All ordinary cross edges
outside the core are retained or added. The removed
same-side external ordinary edges are precisely those to ancestors.
There are boundedly many changed internal, ancestor and core pairs.
Replacing ordinary endpoint weights in their contributions by one
incurs total error $o(1)$, keeping core weights fixed.
Per old vertex the lost contribution is $V(J)+\sum_v\ell_v+o(1)$
and the added contribution is $V(K_i)+o(1)$. The unordered weighted
gain is therefore at least
\[
 kt(b)b\left(V(K_i)-V(J)-\sum_v\ell_v\right)+o(1)
 \ge \frac{kt(b)q}{2pb}+o(1)>C_0/2.
\]
(The $o(1)$ is uniform because $b\le M_2$ and $k\le M_1$ range over finite sets.)
Since $t(b)\ge 1+C_0pb/q$, the excess over the tolerance satisfies
\[
 \frac{kt(b)q}{2pb}-\frac{C_0}{2}
 \ge \frac{kq}{2pb}+\frac{(k-1)C_0}{2}\ge\frac q{2pM_2}.
\]
The error tends to zero uniformly. Any allowed replacement
has gain at most $(C_0/n)\|y\|^2/2=C_0/2$ by the Rayleigh principle.
Thus no non-dummy output occurs. Every DFS tree reaches the dummy
parent intact, and each such tree spans a component. The recursion
bounds its order by $M_2$. The constants were chosen in order:
the core bound, $M_1$, the function $\Gamma$, and finally $M_2$.
All depend only on the fixed family and tolerance, not on $n$ or
the selected pieces.
\end{proof}

\section{Exact symmetry and balance}
\begin{proof}[Proof of Theorem~\ref{newmain}]
Apply Theorem~\ref{components33} with $C_0=0$ and set $R=C$,
which already contains $B$. Each remaining component within
a side has order at most $m$, and each remaining vertex has
$d^+(v)\le m-1+|C|$. In view of~\eqref{eq:pointwise-explicit}, its
missing cross degree is bounded by an integer $c$ depending only on
$\F$; the bounds on $m$ and $|C|$ are independent of the sequence.
Classify components by side, graph and exact neighbourhoods in $R$
up to position-preserving isomorphism. Call a type \emph{frequent} if it has more than $2f+fc+m$ components,
and \emph{rare} otherwise. We first show that each component of
frequent type is already complete to all vertices across outside~$R$.
Suppose this fails, and add the
missing edges at one copy $J$ of such a component. This replaces $J$ by a block $J'$ with
the same labels, complete to the ordinary vertices across, and
Lemma~\ref{safe} applies with $X=V(J)$, the single block $J'$, and the
position-preserving maps onto the other copies of the type as supply.
Exceptional incidences are exact. An ordinary vertex $z$ across misses at
most $c$ vertices, hence spoils at most $c$ disjoint copies, so
$\mu=c$. There are at least $2f+fc+m\ge f(c+1)+1$ supply maps, so the
enlarged graph is $\F$-free. Since $G$ is connected, adding these edges strictly increases the spectral
radius, contradicting $G\in\SPEX(n,\F)$.
Now move all components of rare type to the exceptional set. This costs
boundedly many vertices, since there are boundedly many types. After
the move, the frequent copies still have identical labels
within each type and the ordinary sides form a complete join.
This conclusion applies to every maximiser, before any symmetrisation is performed.

We maintain the following invariant. The graph is extremal, its
ordinary sides form a complete join, and each processed ordinary
side consists of symmetric copies of one type. On unprocessed
sides the original frequent types retain their multiplicities
and identical labels within each type relative to the current
exceptional set. This holds initially by the preceding paragraph.
Process the sides successively. On the current side choose the most
numerous type $T$ of order $k$, with linearly many copies.
For a component $J$ let $g_J$ be its vector of external neighbour
weight sums using the current unit Perron vector. Define
\[
 \varrho(J)=g_J^t(\lambda I-A_J)^{-1}g_J/|J|.
\]
Distinct components on the current ordinary side are pairwise
nonadjacent. Hence for any union of such components, each $g_J$
is determined entirely by the vector outside that union. A new
copy of a type already on this side receives the same external
input as an old copy, up to the prescribed isomorphism.
For a union of components with the outside vector fixed, the maximum
contribution involving their coordinates to the form $A-\lambda I$
is $\sum_J |J|\varrho(J)$: complete the square separately in
$2g_J^t u-u^t(\lambda I-A_J)u$, using $\lambda>m$. The old vector
attains that maximum by its equations. Initially on this side
$\varrho(T)\ge \varrho(J)$ for each other type: otherwise replace $|J|$ copies
of $T$ by $k$ copies of $J$, improving the form. This replacement
is safe by Lemma~\ref{safe}: $X$ is the set of removed copies of $T$,
the blocks are the $k$ new copies of $J$, and the supply consists of
the more than $2f$ real copies of $J$, which are disjoint from $X$.
Here $\mu=0$, since ordinary cross edges are complete and exceptional
labels are exact. Earlier processed sides do not
alter the counts or symmetry of types on unprocessed sides: all
ordinary cross pairs stay complete, and any newly exceptional
vertices from earlier sides are complete to unprocessed sides.

In one operation replace as many other components as possible with
total order divisible by $k$ by copies of $T$. Fewer than $k$
other components remain, since any $k$ orders have a nonempty
subsum divisible by $k$ by prefix sums modulo $k$. Lemma~\ref{safe}
certifies safety, with the linearly many untouched copies of $T$ as
supply and $\mu=0$ as above, and the maximised form cannot decrease.
Thus the result is still extremal. Move the remaining other components
to the exceptional set. This costs at most $m^2$ vertices per side
and preserves symmetry. No equality propagation within a side is
needed.
To check the invariant, a newly exceptional component has no
edges to the retained copies on its own side and is complete to all
other ordinary sides. Thus the enlarged labels agree within
each retained type. The replacement keeps all ordinary cross
edges and leaves prior exceptional incidences on other sides
unchanged. Extremality follows because the optimised nonzero
vector has nonnegative form at $\lambda$ and the new graph is
allowed. At the next step we use its own Perron vector.

Write $n_i$ for final ordinary sizes, $S_i$ for sums of the new
scaled Perron weights $y$ on them, and $\bar y_i=S_i/n_i$.
We have $n_i=n/p+o(n)$ and $y_v=1+o(1)$ uniformly at ordinary
vertices by the same model comparison as in Lemma~\ref{newbase}:
the new graph differs from a balanced model in $o(n^2)$ edges
and ordinary degrees are $\alpha n+o(n)$. In particular, for all
large $n$ the ordinary weights lie in $[1/2,2q]$ and all weights are
at most $2q$. Fix a bound $r_*$ on the size of the enlarged
exceptional set, depending only on $\F$. For each ordinary vertex the
eigen-equation differs from the sum over the other ordinary sides
by a nonnegative amount at most $2q(m-1+r_*)$. Averaging on each side
therefore gives
$\lambda(\bar y_i-\bar y_j)=S_j-S_i+O(1)$, whence
\begin{equation}\label{eq:balance-uniform}
 (1+n_j/\lambda)(S_i-S_j)=(n_i-n_j)\bar y_i+O(1).
\end{equation}
The absolute error in~\eqref{eq:balance-uniform} is at most
$4q^2(m-1+r_*)$, since $n_j/\lambda\le2q$ for all large $n$.
In particular the bounds in this comparison depend only on
$m,r_*,p$, not on the cut, the labels or the graph sequence.
For distinct sides $i,j$ with $n_i\ge n_j$, consider moving a union $Z$ of $k_j$ copies
of order $k_i$ from $i$ to $j$, replacing them by $k_i$ copies of the type on side
$j$, each of order $k_j$. Safety follows from Lemma~\ref{safe} with $X=Z$, the $k_i$ new
copies as blocks, and the untouched copies on side $j$ as supply.
There are linearly many of them, they have the same exceptional
labels, and the only ordinary external edges required of a new block
run to sides other than $j$, where they exist in $G$. Thus $\mu=0$.
Writing $s=\sum_Z y_v$, the change in weighted unordered edge sum
is $s(S_i-s-S_j)+O(1)$. In detail the new pairs to the old side outside
$Z$ contribute $s(S_i-s)$ up to bounded old internal terms, and
the deleted cross pairs contribute $-sS_j$. Pairs within $Z$ and
pairs from $Z$ to exceptional vertices have bounded total weight.
In fact the absolute error is at most
\[
 c_*=(2q)^2\left(\binom{m^2}{2}+m^2 r_*\right),
\]
since $|Z|=k_i k_j\le m^2$. The supply is abundant for every
sufficiently large $n$. As $1/2\le s\le2q m^2$, extremality gives
\[
 S_i-S_j\le s+c_*/s\le 2q m^2+2c_*.
\]
Together with~\eqref{eq:balance-uniform} and $\bar y_i\ge1/2$, this
bounds $n_i-n_j$ by a constant depending only on $p,m,r_*$.
Applying the same argument to each ordered pair with $n_i\ge n_j$,
and using $\sum_i n_i=n-|R|$, gives $n_i=n/p+O(1)$ uniformly.
A single constant bounds these errors, the exceptional set and
component orders. This is precisely the required class $\D$.
\end{proof}

\section{Inverse-order spectral stability}
\begin{proof}[Proof of Theorem~\ref{near27}]
Use a nonnegative eigenvector $y$ with $\|y\|^2=n$. For every allowed
replacement graph $G'$ of the same order and any vector $z$,
\begin{equation}\label{tol27}
 z^t(A(G')-\lambda I)z\le (C_0/n)\|z\|^2 .
\end{equation}
In particular the gain in unordered weighted edges at fixed $y$ is
at most $C_0/2$. Theorem~\ref{components33} gives the bounded core and bounded internal components. Its proof also gives the uniform degree and weight estimates needed below.

\paragraph{Missing pairs.}
Take $C\supseteq B$ from Corollary~\ref{core32} and let $m$ bound the orders
of the components of $G[V_i\setminus C]$ (Theorem~\ref{components33}).
A \emph{type} is a side, an isomorphism class of a component and its exact
neighbourhood in $C$ (position-preserving); there are boundedly many.
Let $c$ be an integer bound on the number of cross vertices missed
by an ordinary vertex, obtained from~\eqref{eq:tolerant-pointwise}
and $d^+(v)\le m-1+|C|$. This bound depends only on $\F,C_0$.
Call a type \emph{frequent} if it has more than
$T_0:=2f+fc+m$ copies, \emph{rare} otherwise. Let $Q$ be the set of
missing cross pairs joining vertices of two frequent components on
different sides, and $G^+=G+Q$.

\emph{Claim: $G^+$ is $\F$-free.} Suppose $\Phi\subseteq G^+$ is a copy of
a member of $\F$. Let $K_1,\dots,K_s$ ($s\le f$) be the frequent
components meeting $\Phi$ and let $Z_0=V(\Phi)\setminus\bigcup K_l$; these
vertices lie in $C$ or in rare components. Fix the vertices of $Z_0$ and choose images of the components
$K_1,\ldots,K_s$ in that order. At step $\ell$ choose an original
copy $K'_\ell$ of the same type as $K_\ell$, disjoint from $V(\Phi)$
and from all previously chosen copies. These conditions exclude at
most $f+(f-1)$ copies. Use a label-preserving isomorphism to map
the used positions of $K_\ell$ into $K'_\ell$.

Require all edges from these positions to vertices already mapped
to be preserved. Edges to $C$ are automatic by the labels, since
no pair of $Q$ meets $C$. There are no edges to other ordinary
components on the same side. Each already mapped ordinary vertex
on another side misses at most $c$ vertices across in $G$, so it
rules out at most $c$ disjoint candidate copies. This excludes at
most $fc$ further copies. More than $T_0$ copies are available, so
the choice is possible. Edges to later components are checked when
those components are mapped. The resulting map is injective and
preserves every edge, since $G^+[Z_0]=G[Z_0]$ and each component
is mapped isomorphically. This contradicts the $\F$-freeness of $G$.

By~\eqref{tol27} the weighted gain from adding $Q$ is at most $C_0/2$.
All ordinary weights outside $C$ are $1+o(1)$ uniformly, so
$|Q|(1-o(1))\le C_0/2$. Since $C_0$ is fixed and $|Q|$ is an integer,
this implies $|Q|\le\lfloor C_0/2\rfloor$ for all sufficiently large
$n$: even the next integer strictly exceeds $C_0/2$. Let $R$ be the
union of $C$, all rare components, and all components incident with a pair
of $Q$; then $|R|\le|C|+(\#\text{types})T_0m+2|Q|m=O(1)$. In $G-R$ every
remaining component is frequent and has no missing cross pair to the
others, so the sides form an exact complete join of components of order
at most $m$.

\paragraph{Balance without symmetrising.}
Relative to the enlarged exceptional set there are still boundedly
many types, hence linearly many copies of some type on each side.
For any two remaining sides with $n_i\ge n_j$, use the transfer in
the proof of Theorem~\ref{newmain} with these two abundant types.
The ordinary components may have several types, but their degrees
and orders are still bounded by the same $m$. Let $r_*$ now be a
uniform bound on $|R|$. All ordinary weights are $1+o(1)$ and all
weights are bounded by $2q$ for sufficiently large $n$.
The averaged equations and the weighted-gain computation in that
proof use only bounded internal degrees, bounded exceptional set,
and complete cross edges, so~\eqref{eq:balance-uniform} and the bounds
on $s$ and $c_*$ apply with this $r_*$. Safety follows from
Lemma~\ref{safe}, with the untouched destination copies as supply.
Inequality~\eqref{tol27} now gives
\[
 s(S_i-s-S_j)-c_*\le C_0/2,
 \quad S_i-S_j\le 2qm^2+2c_*+C_0.
\]
Equation~\eqref{eq:balance-uniform} bounds each $n_i-n_j$ uniformly
in terms of $p,m,r_*,C_0$. Since $\sum_i n_i=n-|R|$, this proves the
claimed uniform balance without any symmetrisation.
\end{proof}

\section{A finite rational optimisation}
\label{stage34}
We compute the constant term using the first pruning alone. The
subsequent profile formulation for short paths is independent of
the definition of the finite list.

\paragraph{Finite bounds.}
Take $\eta=1/(20pf)$ and let $B_\eta$ be the bound of Step~1 in the
proof of Lemma~\ref{newbase}. Put
\[
 B_0:=B_\eta=\lceil 2f(2/\eta)^{pf}\rceil,\quad C_* = B_0+p(r-1).
\]
By Lemma~\ref{newbase}, $|B|\le B_0$, and hence $|C|\le C_*$ for the
set $C$ of Corollary~\ref{core32}. Use $M_1=M_{C_*}(f)$ from Auxiliary
Lemma~\ref{recursion}. Neither bound requires computing the
thresholds of Corollary~\ref{core32}.

\begin{theorem}\label{finite34}
Under the hypotheses of Theorem~\ref{newmain}, use a core $W$ of size at most $C_*$ and one labelled connected
graph $J_i$ of order at most $M_1$ on each side. Keep the core
independent. Call this template admissible if $f$ disjoint copies
per side with the prescribed labels and complete ordinary join
avoid $\F$. Put
\[
 P=\frac2p\sum_i\frac{e(J_i)}{|J_i|}
       +\sum_{w\in W}(2z_w+qz_w^2),\quad
 z_w=\frac1p\sum_i\frac{|N(w)\cap J_i|}{|J_i|}-\alpha .
\]
Then the rational number $\beta=\max P$ over this finite list
satisfies
$\operatorname{spex}(n,\F)=\alpha n+\beta+o(1)$.
No admissible fixed template of arbitrary finite size has a larger
value.
\end{theorem}
\begin{proof}
A forbidden embedding touches at most $f$ copies, so the finite test
suffices for arbitrary multiplicities. Extra rounding singletons
with no core edges map to fresh copies. Lemma~\ref{newbudget} gives
the lower bound for each fixed template, even without the size
bounds. The list is nonempty by taking one singleton per side and
empty core. Conversely, apply Lemma~\ref{selection} with $C_0=0$. It yields a
compatible tuple $K_1,\ldots,K_p$ with no ancestors, core $W=C$
and test value $\Lambda+o(1)$. The $f$ copies in the selected bundles
certify admissibility, and $|C|\le C_*$ while each $|K_i|$ is at most
$M_{C_*}(f)$.
This proves the formula and global optimality. All tests are finite:
enumerate labelled graphs and label incidences, check injections of
the forbidden graphs and compare rational numbers. The bounds are
very large. There is no practical runtime claim.

\end{proof}

\subsection{A variational formulation for short paths}
Assume here that some witness $L$ has all component orders at most
four. We specify the domain of the variational problem explicitly.

\begin{definition}\label{profile}
A profile has a finite independent core $W$ and on each side $i$
a finite list of classes $a$ with positive masses $m_{ia}$ summing
to one on that side. The masses are fractions of ordinary vertices.
Each class is one of the following.
\begin{enumerate}
\item A fixed star (including a singleton or edge) or triangle $J$
with a subset of $W$ assigned to each position. Put
$d_{ia}=e(J)/|J|$ and let $a_{ia,w}$ be the fraction of positions
whose label contains $w$.
\item A star of unbounded order with a fixed centre label and a
probability distribution on leaf labels $S\subseteq W$.
Put $d_{ia}=1$ and $a_{ia,w}=\Pr(w\in S)$ under this distribution.
\end{enumerate}
A realisation uses any finite number of disjoint copies of each
fixed class and one centre for each unbounded star, with any finite
number of leaves of each positive-probability label. Labels specify
exact core neighbourhoods. Ordinary sides are joined completely,
and there are no other edges. Admissibility means that every such
realisation is $\F$-free. Define
\[
 z_w=\frac1p\sum_{i,a}m_{ia}a_{ia,w}-\alpha,\quad
 \Phi=\frac2p\sum_{i,a}m_{ia}d_{ia}
        +\sum_{w\in W}(2z_w+qz_w^2).
\]
Write $\Phi_p^{\rm prof}(\F)$ for the supremum of $\Phi$ over these
admissible profiles.
\end{definition}

\begin{proposition}\label{profileeq}
Under the short-path hypothesis, $\Phi_p^{\rm prof}(\F)=\beta$.
The supremum is attained using one fixed class on each side.
\end{proposition}
\begin{proof}
Take an optimal admissible template $(W,J_1,\ldots,J_p)$
from Theorem~\ref{finite34}. Suppose $P_4\subseteq J_i$ for some
$i$. Write $L=\bigsqcup_{j=1}^s P_{s_j}$, where $s_j\le4$.
Using a different copy of $J_i$ for each component embeds $L$
on side $i$. Choose $t$ witnessing the definition of $\M(\F)$
for $L$. By admissibility for arbitrary multiplicities we may
take enough further copies for $t$ unused vertices on side $i$
and $t$ vertices on every other side. The complete ordinary join
then contains $(L\sqcup E_t)\vee T_{p-1}((p-1)t)$ as a subgraph,
a contradiction.

Thus every $J_i$ is connected and $P_4$-free. A spanning tree
has diameter at most two and hence is a star, allowing a singleton.
If there are at least three leaves, an edge between two leaves
would form a $P_4$ with the centre and a third leaf. With two
leaves the only additional possibility is a triangle. Assigning
mass one to $J_i$ on each side therefore yields an admissible
profile of value $\beta$.

Conversely take an admissible profile. For an unbounded star of
mass $m$ on side $i$, promote its centre to a new independent core
vertex $u$. Replace the star by singleton classes of masses
$m\Pr(S)$ for the supported leaf labels, with labels $S\cup\{u\}$.
Add $u$ to the labels of every ordinary position on other sides,
including the centres and leaves of any unbounded stars still there.
No other labels change. Each finite realisation of the new profile
embeds into an old one: use the original centre for $u$, choose
the required numbers of leaves of each label, and leave all other
positions fixed. Any old edge from the centre to the old core
can be ignored under ordinary subgraph containment. This proves
admissibility even when several centres are promoted in succession.

All old core fractions are unchanged because the centre had zero
mass. The new vertex has $z_u=m/p$, so the net change in $\Phi$ is
\[
 -2m/p+2m/p+qm^2/p^2=qm^2/p^2.
\]
There are finitely many such promotions. For the remaining fixed
classes, freeze all sides except $i$. The objective is convex in
the mass vector $x$ on that side since its nonlinear terms are
positive multiples of squares of affine functions. Thus
$\Phi(x)\le\sum_a x_a\Phi(e_a)\le\max_{a:x_a>0}\Phi(e_a)$.
Retain one maximising class and drop the others. Admissibility
persists since only classes were deleted. Repeating for all sides
gives a fixed template of value at least the original $\Phi$.
The unrestricted upper bound of Theorem~\ref{finite34} gives
$\Phi\le\beta$.
\end{proof}

\begin{corollary}\label{mass}
Under the hypotheses of Proposition~\ref{profileeq}, let
$\mathcal U$ index the unbounded-star classes of any admissible
profile in Definition~\ref{profile}. Then
\[
 \sum_{(i,a)\in\mathcal U}m_{ia}^2
 \le \frac{p^2}{q}(\beta-\Phi).
\]
In particular, no optimal profile contains an unbounded star of
positive mass. If $\Phi\ge\beta-\varepsilon$, every such class
has mass at most $p\sqrt{\varepsilon/q}$.
\end{corollary}
\begin{proof}
Promote all the indicated centres as in Proposition~\ref{profileeq}.
Each promotion preserves the masses of the remaining classes and
the incidences in the objective of all earlier core vertices,
including previously promoted centres. The resulting admissible
profile has value $\Phi+(q/p^2)\sum_{\mathcal U}m_{ia}^2\le\beta$.
Rearrange and bound each summand by the sum.
\end{proof}
The estimate concerns the profile model. It does not identify
the number of vertices in large components of an arbitrary graph.

\paragraph{Interpretation of the gain.}
The gain $qm^2/p^2$ concerns the profile functional. To see its
spectral meaning in a simple case, let $n$ be even, fix $0<m\le1$, and
let $G_m$ arise from the balanced complete bipartite graph
$K_{n/2,n/2}$ by joining one vertex $c$ of the first side to
$\ell=\lfloor mn/2\rfloor-1$ further vertices of that side (the
leaves). Put $\mu=2\ell/n=m+O(1/n)$. The partition into $\{c\}$, the
leaves $L$, the remaining vertices $R$ of the first side
($|R|=n/2-1-\ell$) and the second side $O$ is equitable, and the Perron
vector is constant on its cells, say $(x_c,x_L,x_R,x_O)$ with $x_O=1$.
Write $\lambda=\rho(G_m)=n/2+e$; since $\lambda\ge n/2$, the equations
\[
 \lambda x_R=\tfrac n2,\quad
 \lambda x_L=x_c+\tfrac n2,\quad
 \lambda x_c=\ell x_L+\tfrac n2,\quad
 \lambda=x_c+\ell x_L+|R|\,x_R
\]
show successively that $x_R\le1$, $x_L$, $x_c=O(1)$ and
then $e=O(1)$. Hence $x_c=1+\mu+O(1/n)$, $x_L=1+\frac2n(x_c-e)+O(n^{-2})$
and $x_R=1-\frac{2e}n+O(n^{-2})$. Substituting into the last equation,
\[
 \tfrac n2+e=\tfrac n2+(1+\mu)x_c-1-e+O(1/n)
 =\tfrac n2+(1+\mu)^2-1-e+O(1/n),
\]
so $e=\mu+\mu^2/2+O(1/n)$, that is,
\[
 \rho(G_m)=\frac n2+m+\frac{m^2}2+O\!\left(\frac1n\right).
\]
For $p=2$, $q=2$ this is exactly $\sum_v b_v/n+q\sum_v b_v^2/n^2$
with $\sum_v b_v/n=m+O(1/n)$ and $b_c/n=m/2+O(1/n)$, i.e.\ the value
$2z_c+qz_c^2$ with $z_c=m/p$ of the promoted core vertex. The linear
term alone, which is all that the unpromoted profile records, would
give only $m$.

\paragraph{Computability of the input witness.}
It is enough to enumerate linear forests of order at most $f$ and
test the defining join with $t=f$. A witness uses at most $f$
positions in each class and unused vertices can be deleted.
A successful forest can be minimised by subgraph inclusion, preserving
the short-path restriction when applicable. Thus the finite procedure
can start from $\F$ alone.

\section{Eventual spectral expansion}
\label{stage35}
\begin{theorem}\label{period35}
Under the hypotheses of Theorem~\ref{newmain}, there exists an
integer $P_0\ge1$ such that in each residue class $a$ modulo $P_0$,
a single fixed labelled template with affine copy counts is extremal
for all sufficiently large $n$ in that class. Moreover
\[
 \operatorname{spex}(n,\F)=\alpha n+\beta+
       \sum_{j\ge1}c_{a,j}n^{-j},\quad n\equiv a\pmod{P_0},
\]
where the series converges for sufficiently large $n$, its
coefficients are rational, and $\beta$ is from Theorem~\ref{finite34}.
In particular, the error after the constant term is $O(1/n)$.
The assertion concerns the existence of an eventual extremal template in each residue class, not its uniqueness.
\end{theorem}
\begin{proof}
\textit{Finite list.}
By Theorem~\ref{newmain} an extremal graph may be taken with a
bounded exceptional graph $R$ and one bounded labelled connected
graph $J_i$ on side $i$. Put $k_i=|J_i|$ and let $m_i$ denote
its multiplicity. There are finitely many choices of these data
apart from the multiplicities. Here the offsets
$d_i=pk_im_i-n$ are bounded integers, with
$\sum_i d_i=-p|R|$. Include them in the template. Hence
$m_i=(n+d_i)/(pk_i)$, and integrality depends only on the residue
modulo a common multiple $P_0$ of all the $pk_i$. For large $n$
all multiplicities exceed $f$. Freeness is then equivalent to the
test with $f$ copies per side, retaining every core edge. Thus each
residue has a fixed nonempty list of allowed templates, and its
maximum radius is exactly the required optimum for large $n$.

\paragraph{Exact quotient.}
We use the lifting property of equitable partitions
\cite[Section 2.3]{BH} and give the argument for the top eigenvalue here.
Make one cell for each exceptional vertex and one for each position
of $J_i$ across its copies. The partition is equitable. Its matrix
of row neighbour counts is $Q(n)=nQ_0+Q_1$ with rational entries.
An ordinary row has the adjacency row of $J_i$ within its side,
$m_j$ in every column of another ordinary side $j$, and its binary
labels on $R$. An exceptional row has $m_j$ at each adjacent ordinary
position and the exceptional adjacency row on $R$. The largest
eigenvalue of this matrix is the graph radius: averaging a nonnegative
top eigenvector over permutations of identical copies gives a
nonzero cell-constant top eigenvector, and quotient eigenvectors lift.

List ordinary cells first. The limiting matrix $Q_0$ is block
lower triangular with zero exceptional diagonal block. Its ordinary
block sends vectors to side-constant vectors, and acts there as
$(\mathbf1\mathbf1^t-I)/p$. Hence $\alpha$ is a simple eigenvalue,
with all other eigenvalues zero or $-1/p$. The characteristic
polynomial of $Q_0+tQ_1$ has a unique analytic root $\theta(t)$
through $\alpha$ by the implicit function theorem. It is the
largest real eigenvalue for small positive $t$ by separation and
continuity. In particular, when $p=2$ the two limiting roots
$1/2$ and $-1/2$ have equal modulus but lie in disjoint discs of
radius $1/4$. For small positive $t$ the unique root near $1/2$
is real by conjugation symmetry and exceeds every other real root.
For admissible $n$, the nonnegative quotient matrix has its
spectral radius as a real eigenvalue. Thus the graph radius is
$n\theta(1/n)$, even if another eigenvalue has the same modulus.
The Taylor coefficients are rational by comparing successive
powers in the polynomial, since the derivative in the root variable
is nonzero and rational at $(0,\alpha)$.

\paragraph{The constant term.}
For each $w\in R$ put $z_w=p^{-1}\sum_i a_{wi}-\alpha$ with
$a_{wi}$ its adjacent fraction. A right eigenvector of $Q_0$ has
ordinary entries one and exceptional entries $1+qz_w$. A left
eigenvector has entries $1/(pk_i)$ on side $i$ and zero on $R$.
Their scalar product is one. The simple-eigenvalue derivative
formula~\cite[Theorem 1]{GLO} gives $\theta'(0)$ as the left-right
evaluation of $Q_1$. The
ordinary internal entries contribute $2\sum_i e(J_i)/(pk_i)$,
cross offsets contribute $(p-1)\sum_i d_i/p^2=-\alpha|R|$,
and exceptional columns contribute
$\sum_w(\alpha+z_w)(1+qz_w)$. Therefore
\[
 \theta'(0)=\frac2p\sum_i e(J_i)/k_i+\sum_w(2z_w+qz_w^2).
\]
In particular no rounding offset affects the constant term.

\paragraph{Eventual comparison.}
Two real analytic branches through $\alpha$ coincide near zero
or their difference has a first nonzero Taylor coefficient. Its
sign orders them for all sufficiently small positive arguments.
Finitely many comparisons select one eventual winner in each
residue. Theorem~\ref{finite34} forces the same constant $\beta$
for every winning branch. Taking the maximum over finitely many
remainder bounds proves the uniform error estimate.
\end{proof}

\paragraph{Effective information.}
Theorem~\ref{finite34} gives a finite procedure for $\beta$ from
$\F$. For a specified template, arithmetic with the characteristic
polynomial computes any finite prefix of its series. The proof of
Theorem~\ref{period35} uses existence of a uniform structural bound
and eventual comparison of finitely many branches. It supplies
neither an explicit general bound on the onset of the winning
regime nor a procedure here for evaluating the exact optimum at
an arbitrary prescribed order.

\paragraph{Residue dependence for triangles.}
For $\F=\{K_3\}$ the decomposition family contains an edge, and
the usual balanced complete bipartite template has radius
$\sqrt{\lfloor n^2/4\rfloor}$. This is optimal directly: for a
triangle-free graph with a nonnegative top eigenvector, the maximum
row sum of the adjacency matrix squared is at most the number of
edges, since every neighbourhood is independent.
Thus the radius is at most $\sqrt{\lfloor n^2/4\rfloor}$.
For even $n$ the correction vanishes and for odd $n$ the expansion
starts with $n/2-1/(4n)+O(n^{-3})$. Both the order of the error and
the need to allow residue dependence are therefore genuine.

\begin{proposition}\label{p4example}
Let $H=P_4\vee E_4$ and $\F=\{H\}$.
Then $p=2$, the decomposition
family contains $P_4$, and every member of the decomposition family
contains $P_4$ (so no matching belongs to it).
Moreover, $\beta=2$ and
$\operatorname{spex}(n,\F)=n/2+2+O(n^{-1})$.
For $6\mid n$, the construction below has radius exactly $n/2+2$.
\end{proposition}
\begin{proof}
The join has chromatic number three. In a decomposition witness
the vertices sent to the opposite independent side form an
independent set $I$ in $H$. If $I$ lies in $E_4$, then $H-I$
contains $P_4$. If $I$ lies in the path, at least two path
vertices remain, giving a $K_{2,4}$ and hence a $P_4$.
An independent set cannot meet both sides of the join. Thus
every witness contains $P_4$ since the extra isolated positions
cannot support a path. Conversely $P_4$ itself is a witness.

For the lower bound, take the complete join of two unions of
disjoint triangles. A four-vertex path must meet both sides.
If it uses $r$ vertices on the first side, its common neighbours
on that side number at most $3-r$: they must be adjacent within
one triangle to all $r$ vertices. On the other side the bound is
$3-(4-r)$. Thus there are at most two common neighbours in all,
and no copy of $H$. This admissible template has value two.
With $n/6$ triangles on each side the graph is $(n/2+2)$-regular.

For the upper bound take any admissible template of
Theorem~\ref{finite34}. The proof of Proposition~\ref{profileeq}
shows that each $J_i$ is a star or triangle, so $e(J_i)/|J_i|\le1$.
Let $a_w,b_w$ be the two adjacent fractions of a core vertex,
and $t_w=a_w+b_w-1$. Its contribution is $t_w+t_w^2/2$.
If every $t_w\le0$, these contributions are nonpositive and
$P\le2$.

Otherwise fix $w$ with $t_w>0$. Both fractions are positive.
If $|J_i|\ge2$, choose a neighbour $u$ of $w$ in a copy on side
$i$ and an internal neighbour $v$ of $u$, possible by connectedness.
A neighbour $u'$ of $w$ in a different copy gives the path
$v,u,w,u'$. Four neighbours of $w$ on the opposite side are
common to this path, since multiplicities can be arbitrarily
large. This is forbidden. Hence both $J_i$ are singletons and
every vertex with positive $t_w$ is adjacent to both entire sides.
Two such vertices $w,w'$ and two vertices $x,y$ of the first
side would give the path $w,x,w',y$ with four common neighbours
on the second. Thus at most one positive contribution occurs,
and $P\le3/2$ in this case. The finite maximum is therefore two.
The error estimate follows from Theorem~\ref{period35}.
\end{proof}

\section{Sharpness of the stability scale}
\label{audit28}
\begin{theorem}\label{sharp28}
There is a fixed finite family $\mathcal Q$ with $p=2$, with a
linear forest and no star forest in $\M(\mathcal Q)$, such that for
every positive function $g(n)\to\infty$ there are $\mathcal Q$-free
graphs of arbitrarily large orders with
$\rho(G)\ge\operatorname{spex}(n,\mathcal Q)-g(n)/n$
for which no uniform number of deletions bounds the internal
component orders of a maximum cut.
\end{theorem}
\begin{proof}
Let $S$ be a star with 16 leaves with one additional vertex joined
to one leaf. Let $S'$ consist of $K_{1,16}$ with an extra edge
between two leaves. Set $\Pi=K_2\sqcup E_{40}$ and
\[
 \mathcal Q=\{P_{17}\vee E_{40},\ S\vee E_{40},\
 S'\vee E_{40},\ \Pi\vee\Pi\}.
\]
Here $S$ has order 18 and $S'$ has order 17.
The first two graphs are 3-chromatic and the last two are 4-chromatic.
The first gives a linear witness by minimising $P_{17}$ under
subgraph inclusion in the defining join. For a star forest witness, deleting
an independent set from some member would leave a subgraph of a star
forest. The last two members cannot allow this by chromatic number.
In either of the first two, deleting vertices only from the edgeless
side leaves a $P_4$. Deleting an independent set from the other
side leaves at least two vertices there (both graphs contain two
disjoint edges), giving a $K_{2,2}$ with the edgeless side. An
independent set cannot straddle a join. This proves the claimed
decomposition conditions.

\paragraph{Allowed model.}
Join an independent set $B'$ to a part $A'$ consisting of disjoint
$K_{16}$'s, stars and isolated vertices. The common neighbourhood
inside $A'$ of any 20 vertices of $A'$ has order at most one, and
any such common vertex is a star centre with independent internal
neighbourhood. For a copy of any of the first three forbidden
graphs, if at least 20 of the 40 vertices are in $A'$, their common
neighbourhood in the full graph is a subgraph of a star, impossible.
Otherwise the path, $S$ or $S'$ lies entirely in $A'$, also impossible.
For $\Pi\vee\Pi$, the two 40-sets cannot both meet the independent
set $B'$, since they are cross-complete. Hence at least one lies
entirely in $A'$ (in particular, at least 20 of its vertices do). The opposite factor
then lies inside $B'$ plus at most one star centre. Its edge needs
that centre, and its 40-set lies in $B'$. Thus the first factor's
edge lies in $A'$ inside the neighbourhood of this centre, impossible.

\paragraph{Upper estimate used in the construction.}
Proposition~\ref{independent} below uses only the admissibility
check just given and the preliminary spectral estimates. In particular
its proof is independent of the present sharpness claim. Expanding
its upper bound gives
\begin{equation}\label{cap28}
 \operatorname{spex}(n,\mathcal Q)\le n/2+15/2+O(1/n).
\end{equation}
\paragraph{Vanishing mass with diverging branching.}
Take $n=2m$ with $16\mid m$. On the clique side of the allowed
model replace $r^2$ vertices of the clique packing by $r$ disjoint
stars of order $r$, where $16\mid r$, $r\to\infty$,
$r^2=o(n)$ and $r^2=o(g(n))$. For example take the largest multiple
of 16 below $\min(n,g(n))^{1/4}$. The graph has $m^2+\tfrac{15}{2}(m-r^2)+r(r-1)$ edges, so
its all-ones quotient equals
$n/2+15/2-(13r^2+2r)/n\ge n/2+15/2-15r^2/n$.
Thus~\eqref{cap28} gives the required tolerance.
The displayed cut is uniquely maximum up to interchange: flipping
$u,v$ vertices on the two sides with $u+v\le m$ loses
$m(u+v)-2uv\ge m(u+v)/2$ cross edges and gains at most
$\max(15,r)(u+v)$ crossing edges that were internal to the clique
side. Bounded deletion leaves an untouched
star of diverging order. This proves the claim.
\end{proof}

\paragraph{Role of the extra obstruction.}
The $17$-vertex graph $S'$ has a vertex of degree $16$ with
adjacent neighbours and cannot contain the $18$-vertex tree $S$.
Including $S'\vee E_{40}$ ensures the local star description
used in Appendix~\ref{audit29}.

\subsection{Independent spectral bound for the sharpness family}
The following bound follows directly from Lemmas~\ref{newbase}
and~\ref{newbudget} and the elementary construction above.
Its proof, given in Appendix~\ref{audit29}, does not use either pruning.

\begin{proposition}\label{independent}
For the family $\mathcal Q$ of Theorem~\ref{sharp28},
\[
 \operatorname{spex}(n,\mathcal Q)
 \le \frac{15+\sqrt{225+4\lfloor n^2/4\rfloor}}{2}
\]
for all sufficiently large $n$, with equality for $32\mid n$.
\end{proposition}

For $32\mid n$ and $n$ sufficiently large, equality yields the
following explicit instance of Theorem~\ref{period35}:
\[
 \operatorname{spex}(n,\mathcal Q)
 =\frac{15+\sqrt{n^2+225}}2\\
 =\frac n2+\frac{15}{2}+\frac{225}{4n}
      -\frac{50625}{16n^3}+\frac{11390625}{32n^5}+O(n^{-7}).
\]
Here the expansion follows from the binomial series for
$(1+225/n^2)^{1/2}$. For all sufficiently large $n$ the upper bound is
$n/2+15/2+O(1/n)$. Combined with the construction of
Theorem~\ref{sharp28}, it proves sharpness independently of
the general structural and stability results.

\section{Conclusions and further questions}
The linear-forest hypothesis gives two levels of structure.
Theorem~\ref{near27}, with $C_0=0$, controls all maximisers
after bounded deletion.
The replacement in Theorem~\ref{newmain} then selects one maximiser
with a single symmetric component type on each side. The two
pruning steps serve distinct purposes. The first suffices for computing
the constant term, whereas the second controls actual components
and permits the local replacements used for exact symmetry.

The family $\mathcal Q$ shows that the tolerance in
Theorem~\ref{near27} cannot in general be enlarged to $g(n)/n$
for a divergent $g$. For an individual family, it remains natural
to ask which features of the admissible templates permit stronger
stability conclusions.

Three further questions arise from the proof.
\begin{enumerate}
\item Which conditions on $\F$ force every spectral maximiser to
belong to $\D(n,p,\varphi)$ for a common $\varphi$ and all
sufficiently large $n$?
\item Can one derive useful explicit bounds from $\F$ for the
period and the smallest graph order beyond which the winning template in
each residue class is permanent?
\item For $H=P_4\vee E_4$, what are the exact extremisers and
the first inverse-order correction in each residue class?
Proposition~\ref{p4example} determines the constant term, and
its regular construction gives a lower bound when $6\mid n$.
\end{enumerate}

\appendix
\section{Proof of the independent spectral bound}
\label{audit29}

\begin{proof}[Proof of Proposition~\ref{independent}]
Fix $G\in\SPEX(n,\mathcal Q)$ and write $\Lambda=\rho(G)-n/2$.
A balanced join of an independent part with a packing of $K_{16}$'s
and fewer than 16 isolated vertices on the other side gives
$\Lambda\ge15/2-O(1/n)$ by the constant vector.
Here $p=2$ and $f=84$, the order of $\Pi\vee\Pi$. Fix $\eta=10^{-7}$,
which satisfies $\eta<1/(10pf)=1/1680$, and use $B$ of
Lemma~\ref{newbase} in a maximum cut. Write $U_i=V_i\setminus B$. Every ordinary vertex misses at most
$2\eta n$ across for large $n$. Therefore $P_{17},S,S'$ are excluded
within either $U_i$: their at most 18 vertices have at least
$|U_{3-i}|-36\eta n$ common ordinary neighbours across.
A vertex of internal degree at least 16 has only degree-one
neighbours in its ordinary side. An edge joining two neighbours
would give $S'$, and a neighbour adjacent outside the closed neighbourhood of the high-degree vertex would give $S$. Thus each component is a star of
maximum degree at least 16 or has maximum degree at most 15.

For $w\in B\cap V_i$ write $a_w=|N(w)\cap U_i|/|U_i|$,
$c_w=|N(w)\cap U_{3-i}|/|U_{3-i}|$ and $t_w=a_w+c_w-1$.
We prove: \emph{for all large $n$, $B=\varnothing$ and one of $U_1,U_2$ is
edgeless.} Suppose this fails for infinitely many $n$. Pass to such a
subsequence and extract a further one with
constant exceptional size and side assignments, limits of these
fractions for each labelled exceptional vertex,
and limits of the proportions $x_i$ of each $U_i$ in the large stars.
In this section letters for fractions denote their limits.
The cut and minimum degree imply $c_w\ge a_w$, $a_w\ge2\eta$ and
$t_w=a_w+c_w-1\ge0$, hence $c_w\ge1/2$.
Call a vertex positive when $t_w>0$.

\paragraph{Geometric constraints before completing any cross edges.}
Every exceptional vertex has only isolated ordinary neighbours on
its own side, in the sense of degree inside $U_i$. Indeed if $wu$
is a spoke and $uv$ an ordinary internal edge, choose 15 further
ordinary neighbours of $w$ avoiding $u,v$. These exist because
$w$ has at least $\eta n-|B|$ ordinary neighbours on its side.
This gives $S$. The exceptional vertex has at least $n/4-o(n)$
opposite ordinary neighbours and the 17 ordinary vertices
of the tree exclude at most $34\eta n$ of them. This leaves at
least 40 common neighbours, giving $S\vee E_{40}$, a contradiction.
In particular these
isolated neighbours miss $O(1)$ across by Lemma~\ref{newbase}, since
$|B|=O(1)$. Let $w,w'\in B\cap V_i$ be positive, i.e.\ $t_w,t_{w'}>0$ for the limits.
Then $c_w>1/2$ and $c_{w'}>1/2$ (as $2c_w\ge a_w+c_w>1$), so
$\xi:=c_w+c_{w'}-1>0$ is a fixed constant and, for large $n$, $w,w'$
have at least $\xi n/5$ common neighbours in $U_{3-i}$. We claim that
for all large $n$ the sets $N(w)\cap U_i$ and $N(w')\cap U_i$ are
disjoint. If $u$ were a common neighbour, then $u$ is isolated in $U_i$
and misses $O(1)$ vertices across; choose $15$ further neighbours
$u_1,\dots,u_{15}$ of $w$ in $U_i$, which are isolated in $U_i$ and miss
$O(1)$ vertices across. Then $w$ with leaves $u,u_1,\dots,u_{15}$ and the
pendant vertex $w'$ attached at $u$ is a copy of $S$. The $16$ ordinary
vertices exclude only $O(1)$ of the common neighbours of $w,w'$ in
$U_{3-i}$, leaving at least $40$ common neighbours of all $18$ vertices,
which gives $S\vee E_{40}$, a contradiction. Consequently the limits
satisfy $\sum a_w\le1$ over the positive $w$ on each side.

For every exceptional $w\in B\cap V_i$, no edge of an ordinary
component of maximum degree at most $15$ has both endpoints in
$N(w)\cap U_{3-i}$. Suppose $ab$ is such an edge. Then
$d^+(a),d^+(b)\le15+|B|$, so by Lemma~\ref{newbase} each of $a,b$
misses at most $c_1=O(1)$ vertices across, uniformly in $a,b$. By the previous
paragraph $w$ has at least $\eta n-|B|$ ordinary own neighbours
(spokes); they are isolated in $U_i$ and each misses $O(1)$ vertices
across. Choose a spoke $u$ adjacent to both $a$ and $b$; at most
$2c_1$ spokes are excluded. Next choose
$z_1,\dots,z_{40}\in N(w)\cap N(u)\cap U_{3-i}\setminus\{a,b\}$;
there are at least $n/4-o(n)$ candidates since $c_w\ge1/2$ and $u$
misses $O(1)$ vertices. Finally choose
$t_1,\dots,t_{40}\in U_i\setminus\{w,u\}$ adjacent to all of
$a,b,z_1,\dots,z_{40}$. Each of these 42 ordinary vertices misses at
most $2\eta n$ across, so at most $84\eta n+O(1)$ candidates are
excluded at this last step. All choices avoid previously used
vertices. The sets $\{a,b,z_1,\dots,z_{40}\}$ and
$\{w,u,t_1,\dots,t_{40}\}$ are completely joined and carry the edges
$ab$ and $wu$, so they contain $\Pi\vee\Pi$, a contradiction. Edges of
stars of degree at least $16$ are not covered by this claim; they are
accounted for by $x$ below.

\paragraph{An edge-rich side.}
Let $d_i^0$ be the limit, after extraction, of the edge count in
ordinary components of maximum degree at most 15 divided by $|U_i|$.
For ordinary internal edges the upper budget
$\Lambda\le\sum b_v y_v/n+o(1)$ counts the sum of endpoint weights
divided by $n$. On the bounded-degree components weights are uniformly
$1+o(1)$ by Lemma~\ref{newbase}; on stars both are at most $2+o(1)$,
since $y_v=qd(v)/n+o(1)\le q+o(1)=2+o(1)$. This weighted form
$\Lambda\le\sum_vb_vy_v/n+o(1)$ is the one proved inside
Lemma~\ref{newbudget}; it carries no $O(\eta)$ error from the large
stars.
A fixed exceptional vertex has limiting weight $a_w+c_w$.
For ordinary endpoints the sum of absolute differences from 1 is
$o(n)$ by Cauchy--Schwarz. For $w\in B$, the signed count of
ordinary incidences divided by $n$ tends to $t_w/2$. The sum
of endpoint weights on these pairs may be replaced by $2+t_w$
with total error $o(n)$. Their normalised contribution tends to
$t_w+t_w^2/2$. Pairs inside $B$ give $o(1)$. Dropping missing
ordinary pairs and passing to the limit gives
\[
 15/2\le\sum_{i=1}^2(d_i^0+2x_i)+
 \sum_{w\in B}(t_w+t_w^2/2).
\]
The last sum is at most 3 by disjointness and $t_w\le a_w$.
Hence $\sum_i(d_i^0+2x_i)\ge9/2$, and since $x_i\le1$ this gives
$d_1^0+d_2^0\ge9/2-4=1/2$. Relabel so $d_1^0\ge1/4$.
There are at least $n/10$ edges of these bounded-degree components
eventually, giving a matching of size at least $n/300$ by greedily
discarding at most 30 edges per choice. Any ordinary edge in $U_2$
misses at most $4\eta n$ matching edges through its endpoints.
A cross-complete pair of edges would extend to $\Pi\vee\Pi$: first
choose 40 ordinary vertices common to the opposite edge, then 40
on the other side common to all 42, as above. Hence $U_2$ is edgeless
for all sufficiently large $n$ along the extracted subsequence.
If its constant exceptional size were zero, both assertions of
the initial claim would now hold, contrary to the choice of
subsequence. We may therefore assume that this constant size is
positive and eliminate the remaining possibility below.

\paragraph{Eliminating the exceptional set.}
Put $s=\sum_{w\in B\cap V_1,\ t_w>0}a_w$, $x=x_1$ and $d=d_1^0+2x$.
The isolated ordinary neighbours on side 1 occupy fraction $s$
and avoid the large stars. Hence
$d_1^0\le(15/2)(1-s-x)$, so $d\le(15/2)(1-s)$.
If there is any positive vertex on side 2, take the largest $c$
among them. By the preceding claim every edge of a component of
maximum degree at most $15$ in $U_1$ has an endpoint outside $N(w)$,
and each vertex lies on at most $15$ such edges. Hence
$d_1^0\le15(1-c)$, and
\[
 d\le 2x+\min\{(15/2)(1-x),15(1-c)\}
 \le 15/2-(11/2)(2c-1).
\]
The two terms inside the minimum agree at $x=2c-1$,
where the displayed upper bound is largest. On either side a
positive vertex contributes at most $3t_w/2\le3a_w/2$.
For a positive $u$ on side 2, $a_u\le c_u\le c$ implies
\[
 t_u/a_u=1-(1-c_u)/a_u\le (2c-1)/c.
\]
Since the positive $a_u$ on side 2 sum to at most one and $c>1/2$,
their total spectral contribution is at most $3(2c-1)$.
Averaging the first bound on $d$ with weight $1/4$ and the
second with weight $3/4$ gives a loss of at least
$(15/8)s+(33/8)(2c-1)$ from $15/2$. This strictly exceeds the
combined gain $(3/2)s+3(2c-1)$, a contradiction. With no positive
vertex on side 2 the first bound alone gives $s=0$, so all gains
vanish. Equality forces $x=0$ and $d_1^0=15/2$.
There are only $o(n)$ isolated vertices in $U_1$, excluding even
zero-excess exceptional vertices on side 1.

All but $o(n)$ vertices of $U_1$ belong to $K_{16}$ components.
Indeed bounded-degree components have uniformly bounded order by
the $P_{17}$ exclusion and breadth-first search: their diameter is
at most 15 and their maximum degree at most 15. Let $N_*$ be a
common order bound. Their total deficit from degree 15 is $o(n)$.
Every component that is not 15-regular contains at least one vertex
of deficit at least one, so there are $o(n)$ such components and
they contain at most $N_*\,o(n)=o(n)$ vertices. Together with $x=0$,
this shows that all but $o(n)$ vertices of $U_1$ belong to
15-regular components. A longest path in such a component
has exactly 16 vertices, since each endpoint has 15 neighbours on
it. Its endpoints are adjacent, giving a spanning cycle on the path
vertices. Any vertex outside that cycle in the connected component
would give a longer path by entering the cycle. Thus the component
is $K_{16}$. By the constraint on edges in components of maximum degree at
most 15, any exceptional vertex on side 2 has at most one neighbour
in each such clique. Its total number of neighbours in $U_1$ is
therefore at most $|U_1|/16+o(n)$, contrary to $c_w\ge1/2$.
Thus the remaining case of positive exceptional size is also
impossible. Both possibilities for the extracted constant exceptional
size have been contradicted, and the claim stated at the start of
the proof holds for all sufficiently large $n$.

\paragraph{Finite spectral bound.}
By the claim we may assume $B=\varnothing$ and (after relabelling) that
$U_2$ is independent, so $V_i=U_i$. Complete the cross edges for an upper comparison only, writing
$m=|U_1|$, $l=|U_2|$ and $\rho$ for the resulting radius.
Then $\rho\ge n/2$ for large $n$. For a component $K$ on side 1
put $R_K={\bf1}^t(\rho I-A_K)^{-1}{\bf1}$. If its maximum degree
is at most 15, the geometric series gives $R_K\le |K|/(\rho-15)$.
For a star of order $b$ the two eigen-equation inputs, or direct
inversion, give
\[
 R_K=\frac{b\rho+2(b-1)}{\rho^2-(b-1)}
 \le \frac b{\rho-15}.
\]
Indeed after clearing positive denominators the required difference
is $(13b+2)\rho+30(b-1)-b(b-1)>0$ since $b\le n\le2\rho$.
All vertices on the independent side have the same weight. Summing
the equations gives $\rho=l\sum_K R_K$, so
$\rho(\rho-15)\le lm\le\lfloor n^2/4\rfloor$. For $32\mid n$
the balanced clique packing attains the bound. Indeed the equitable
matrix on the two sides is
$\left(\begin{smallmatrix}15&n/2\\ n/2&0\end{smallmatrix}\right)$.
Its positive eigenvector lifts to a positive graph eigenvector,
and its positive eigenvalue is the claimed bound.
\end{proof}


\begin{thebibliography}{99}
\setlength{\itemsep}{1pt}
\bibitem{BH} A. E. Brouwer and W. H. Haemers, \emph{Spectra of Graphs}, Universitext, Springer, New York, 2012.
\bibitem{Byrne} J. Byrne, A sharp spectral extremal result for general non-bipartite graphs, \emph{Linear Algebra Appl.} 733 (2026), 75--115.
\bibitem{CDT} S. M. Cioab\u{a}, D. N. Desai and M. Tait, The spectral radius of graphs with no odd wheels, \emph{European J. Combin.} 99 (2022), 103420.
\bibitem{ESS} P. Erd\H{o}s and M. Simonovits, A limit theorem in graph theory, \emph{Studia Sci. Math. Hungar.} 1 (1966), 51--57.
\bibitem{ES} P. Erd\H{o}s and A. H. Stone, On the structure of linear graphs, \emph{Bull. Amer. Math. Soc.} 52 (1946), 1087--1091.
\bibitem{FTZ} L. Fang, M. Tait and M. Zhai, Decomposition family and spectral extremal problems on non-bipartite graphs, \emph{Discrete Math.} 348 (2025), 114527. 
\bibitem{FGKLZ} L. Fang, S. Goryainov, D. Krotov, H. Lin and M. Zhai, The spectral Tur\'an problem: Characterizing spectral-consistent graphs, \emph{Discrete Math.} 350 (2027), no.~3, 115496.
\bibitem{GLO} A. Greenbaum, R.-c. Li and M. L. Overton,
First-order perturbation theory for eigenvalues and eigenvectors,
\emph{SIAM Rev.} 62 (2020), 463--482. 
\bibitem{NikTuran} V. Nikiforov, Bounds on graph eigenvalues II, \emph{Linear Algebra Appl.} 427 (2007), 183--189.
\bibitem{Nik} V. Nikiforov, Stability for large forbidden subgraphs, \emph{J. Graph Theory} 62 (2009), 362--368.
\bibitem{NikESB} V. Nikiforov, A spectral Erd\H{o}s--Stone--Bollob\'as theorem, \emph{Combin. Probab. Comput.} 18 (2009), 455--458.
\bibitem{Nokhodkar2026} A.-H. Nokhodkar, Clique--Tur\'an joins: Spectral extremality and the icosahedron problem, \href{https://arxiv.org/abs/2612.27529v1}{arXiv:2612.27529v1} [math.CO], 2026.
\bibitem{SimonStab} M. Simonovits, A method for solving extremal problems in graph theory, stability problems, in: \emph{Theory of Graphs (Proc. Colloq., Tihany, 1966)}, Academic Press, New York, 1968, pp. 279--319.
\bibitem{Simonovits} M. Simonovits, Extremal graph problems with symmetrical extremal graphs. Additional chromatic conditions, \emph{Discrete Math.} 7 (1974), 349--376. 
\bibitem{SimonovitsDIMACS} M. Simonovits, How to solve a Tur\'an type extremal graph problem? (linear decomposition), in: \emph{Contemporary Trends in Discrete Mathematics}, DIMACS Ser. Discrete Math. Theoret. Comput. Sci. 49, Amer. Math. Soc., Providence, RI, 1999, pp. 283--305.
\bibitem{Turan} P. Tur\'an, Eine Extremalaufgabe aus der Graphentheorie, \emph{Mat. Fiz. Lapok} 48 (1941), 436--452.
\bibitem{WKX} J. Wang, L. Kang and Y. Xue, On a conjecture of spectral extremal problems, \emph{J. Combin. Theory Ser. B} 159 (2023), 20--41. 
\bibitem{Zhang} W. Zhang, Spectral skeletons and applications, \emph{Discrete Math.} 349 (2026), no.~8, 115110.
\end{thebibliography}
\end{document}